\documentclass[11pt,reqno]{amsart}
\usepackage[margin=1.15in]{geometry}
\usepackage{amsmath,amssymb,amsthm,mathtools}
\usepackage{booktabs,array,longtable}
\usepackage{enumitem}
\usepackage[dvipsnames]{xcolor}
\usepackage[colorlinks=true,linkcolor=MidnightBlue,citecolor=OliveGreen,urlcolor=MidnightBlue]{hyperref}
\usepackage{tikz-cd}
\usepackage[expansion=false]{microtype}
\usepackage{hyperref}
\allowdisplaybreaks

\numberwithin{equation}{section}
\theoremstyle{plain}
\newtheorem{theorem}{Theorem}[section]
\newtheorem{proposition}[theorem]{Proposition}
\newtheorem{lemma}[theorem]{Lemma}
\newtheorem{corollary}[theorem]{Corollary}
\newtheorem{conjecture}[theorem]{Conjecture}

\newtheorem{maintheorem}{Theorem}

\theoremstyle{definition}
\newtheorem{definition}[theorem]{Definition}

\theoremstyle{remark}
\newtheorem{remark}[theorem]{Remark}

\numberwithin{equation}{section}
\def\today{\ifcase\month\or Jan\or Febr\or  Mar\or  Apr\or May\or Jun\or  Jul\or Aug\or  Sep\or  Oct\or Nov\or  Dec\or\fi \space\number\day, \number\year}

\newcommand{\Hb}{\overline{\mathcal H}_3}
\newcommand{\Hc}{\mathcal H_3}
\newcommand{\Mb}{\overline{M}_{0,8}}
\newcommand{\Mt}{\widetilde M_{0,8}}

\newcommand{\A}{\mathcal A}
\newcommand{\C}{\mathbb C}
\newcommand{\Q}{\mathbb Q}
\newcommand{\Z}{\mathbb Z}
\newcommand{\PP}{\mathbb P}
\newcommand{\Fp}{\mathbb F}
\newcommand{\SL}{\mathrm{SL}}
\newcommand{\GL}{\mathrm{GL}}

\newcommand{\Sym}{\mathrm{Sym}}
\newcommand{\Proj}{\operatorname{Proj}}

\newcommand{\Pic}{\operatorname{Pic}}
\newcommand{\ord}{\operatorname{ord}}
\newcommand{\divv}{\operatorname{div}}
\newcommand{\Ev}{\operatorname{Ev}}
\newcommand{\lead}{\operatorname{lead}}
\newcommand{\vd}{v}

\newcommand{\CC}{\mathbb C}

\newcommand{\EE}{\mathbb E}

\newcommand{\GG}{\mathbb G}
\newcommand{\LL}{\mathbb L}
\newcommand{\QQ}{\mathbb Q}

\newcommand{\ZZ}{\mathbb Z}

\title[Modular forms of genus three]{Rings of hyperelliptic and Siegel modular \\ forms of genus three}

\author{Fabien Cl\'ery}
\address{Department of Mathematics, Loughborough University, UK}
\email{cleryfabien@gmail.com}

\author{Gerard van der Geer}
\address{Korteweg-de Vries Instituut, Universiteit van
Amsterdam, Postbus 94248,
1090 GE  Amsterdam, The Netherlands.}
\email{g.b.m.vandergeer@uva.nl}

\begin{document}

\begin{abstract}
Let $\Hb$ be the moduli stack of stable hyperelliptic curves of genus three and 
${\LL}$ the determinant of the Hodge bundle on $\Hb$. We determine the ring 
$R=\bigoplus_kH^0(\Hb,{\LL}^{\otimes k})$ of scalar-valued modular forms on 
$\Hb$ in characteristic $0$. These hyperelliptic modular forms are described in terms
of invariants of binary octics.
We prove that $R$ is a Cohen--Macaulay normal domain of dimension $6$
filtered by the order of vanishing along a boundary divisor, with 
canonical module $R^{\ge-2}(-6)$. We give a homogeneous system of parameters of 
weights $12,12,12,20,28,30$, and determine the Hilbert series and a set of $26$ generators.
The proof is purely algebraic. From it we can deduce generators for the ring of
Siegel modular forms and of Teichm\"uller modular forms of genus three,
thus recovering results of Tsuyumine and Lercier-Ritzenthaler.
These results on Cohen-Macaulayness and the Hilbert series
extend to all characteristics different from $2,3,5,7$.
\end{abstract}
\maketitle
\setcounter{tocdepth}{1}
\tableofcontents
\begin{section}{Introduction}
The moduli space $\overline{\mathcal{M}}_3$ of curves of genus three,
the moduli space  $\tilde{\mathcal{A}}_3$ of principally polarized abelian threefolds
and the moduli space $\overline{\mathcal{H}}_3$ of hyperelliptic curves of genus three,
each carry a determinant Hodge bundle $\det({\EE})$ and these line bundles 
are compatible via the natural maps 
$$
\Hb \to \overline{\mathcal{M}}_3 \to \widetilde{\A}_3
$$
between these spaces. Therefore we denote this line bundle just by ${\LL}$.
For a fixed algebraically closed field $K$ of characteristic $\neq 2$
we then have a graded ring of (scalar-valued) hyperelliptic 
modular forms on $\overline{\mathcal{H}}_3$
$$
R(\overline{\mathcal{H}}_3\otimes K)= \oplus_k H^0(\overline{\mathcal{H}}_3 \otimes K, {\LL}^k)
$$
and similar rings $R(\tilde{\mathcal{A}}_3 \otimes K)$ of Siegel modular forms and 
$R(\overline{\mathcal{M}}_3\otimes K)$ of Teichm\"uller modular forms.
Here the index $k$ indicates the weight. 

In this paper we determine the structure of the ring of hyperelliptic modular forms of genus three
and deduce from this generators of the ring of Siegel modular forms
of genus three ($=$ degree three) and that of the ring of Teichm\"uller modular forms of genus three.
The results on Cohen--Macaulayness and Hilbert series hold for all characteristics not equal
to $2,3,5$ and $7$. Generation in characteristic $p$ is stated as a conjecture.

We describe the ring $R(\overline{\mathcal{H}}_3)$ 
of hyperelliptic modular forms of genus three as a subring $R$ 
of the ring $\mathcal{I}$ of invariants of binary octics over $K$. 
In the following summary we let $K={\CC}$ and will omit it from the notation.

The divisor $\delta_1$ of $\overline{\mathcal{H}}_3$ parametrizing stable curves consisting of
an elliptic curve glued to a curve of genus two in a Weierstrass point defines an order $\vd$ on 
the ring of invariants. 
The divisor $\delta_1$ also defines an order 
on the ring of modular forms $R(\overline{\mathcal{H}}_3)$
and we show that the ring $R(\overline{\mathcal{H}}_3)$  
can be identified with a subring of the ring of invariants
$$
R=\{ J \in \mathcal{I}: \deg(J)\equiv 0 (\bmod 3), \vd(J)\geq 0\}
$$
as filtered rings. More precisely, we have the following.

\begin{maintheorem}[Theorem~\ref{prop:octic}]\label{thmA}
For all even $k$ and $\nu\ge0$, we have $H^0(\Hb,{\LL}^k(-\nu\delta_1))=R^{\ge\nu}_k$; 
in particular $H^0(\overline{\mathcal{H}}_3,{\LL}^k)=R_k=\{J\in \mathcal{I}_{3k/2}:\vd(J)\ge0\}$. 
The form $\chi_{28}$ defined by $D^3$ with $D$ the discriminant 
has weight $28$ and order $8$ along $\delta_1$, 
and $R^{\ge\nu+8}=\chi_{28}R^{\ge\nu}$ for all even $\nu\ge-2$.
\end{maintheorem}

Using the filtration $R^{\geq \nu}$ on $R$ defined by $\vd$ we can define graded rings
$$
B(\nu)= R^{\geq \nu}/R^{\geq \nu +2} \qquad \text{for $\nu \in 2 {\ZZ}$} \, .
$$
The grading $B(\nu)=\oplus_k B_k(\nu)$ comes from the weight.
The structure of the ring $R$ is described in the following theorem.

\begin{maintheorem}[Theorem~\ref{thm:CM}, Corollary~\ref{cor:duality}]\label{thmB}
The ring $R$ of hyperelliptic modular forms of genus~$3$ is a Cohen-Macaulay normal
domain of dimension~$6$ 
with canonical module $\omega_R=R^{\ge-2}(-6)$ (forms with at most a double pole along $\delta_1$, 
shifted in weight by $6$) and $a$-invariant $a(R)=-6$.
Each ring  $B(\nu)$ is Cohen-Macaulay of dimension $5$ and its Hilbert series
$B_{\nu}(t)=\sum_k \dim B_k(\nu) t^k$ satisfies
$$
B_{\nu}(t)=-t^{22} B_{4-\nu}(1/t) \qquad \text{and} \quad B_{\nu+8}(t)=t^{28} B_{\nu}(t)\, .
$$
\end{maintheorem}

We also give a set of generators.

\begin{maintheorem}[Theorems~\ref{thm:hsop}, \ref{thm:hilbert} and~\ref{prop:generators}]\label{thmC}
There are six invariants of binary octics 
$$
a_4, a_6, a_{12}, a_{12}^{\prime}, a_{20}, a_{30},
$$
where the degree is $3/2$ times the index and the index gives the weight
as a modular form,
such that
$$
\theta=\{ a_{12}, a_{12}^{\prime}, a_4^3+a_6^2, a_{20}+a_4^5, a_{30}+a_6^5, \chi_{28} \}
$$
forms a homogeneous system of parameters of $R$. Then the ring 
$R$ is a free $K[\theta]$-module of rank $2880$
with generating function
$$
\sum_{k} \dim R_k t^k= \frac{N(t)}{(1-t^{12})^3(1-t^{20})(1-t^{28})(1-t^{30})}
$$
with $N\in {\ZZ}_{\geq 0}[t]$ an explicit polynomial of degree $108$. The ring $R$ is generated by $26$ forms
of weights between $4$ and $30$.
\end{maintheorem}

All these generators are primitive octic invariants normalised by a sign. 
The parameters are found by restricting to $\delta_1$: the restrictions of $a_4,\ldots,a_{30}$ 
are explicit polynomials in the genus~$2$ forms $\psi_4, \psi_6, \chi_{10}, \chi_{12}$ 
 and genus $1$ modular forms $E_4,E_6$  
(Proposition \ref{prop:restrictions}), without common zero. 
Given Theorem \ref{thmB}, the dualities reduce the Hilbert series
to finitely many dimensions of spaces of octic invariants, which are determined by matching
upper and lower bounds.

Over $\Z$ the generators are not quite right: the index of the algebra they generate in the 
lattice of integral forms is divisible by $11$, $443$ and $1741$. Replacing three of them 
by their saturations gives $26$ forms that generate the integral forms of weight $\le50$ 
away from $2,3,5,7$, and modulo $11$, $443$ and $1741$ in weights $\le108$, which suffices 
for all weights given Kawamata--Viehweg vanishing in characteristic $p$ 
(Proposition~\ref{prop:integralgens}, Corollary~\ref{cor:integralgens}); 
we conjecture that they work in every characteristic $p\ge11$, 
as Igusa's generators do in genus $2$ for $p\ge5$.

\subsection{Siegel modular forms}
We also show that ${\rm Proj}(R)$ can be identified with the normalization
of the Torelli image of $\overline{\mathcal{H}}_3$
in the Satake compactification $\mathcal{A}_3^*$ of $\mathcal{A}_3$. 

We let $T$ be the image of $R(\mathcal{A}_3)$ in $R$ by pulling back Siegel modular forms
to $\overline{\mathcal{H}}_3$.  This is a graded ring.
We know that 
$$
T \cong R(\mathcal{A}_3)/(\chi_{18})
$$
with $\chi_{18}$ the Siegel modular form  whose divisor is the hyperelliptic locus.
We can describe the image $T$ in $R$ by looking at the Taylor series 
 of hyperelliptic
modular forms along the divisor $\delta_1$. By \cite{CFG-Selecta} Siegel modular forms of degree
three can be described by invariants of ternary quartics that satisfy an order condition along the
locus of double conics. Our results on $R$ enable us to get generators for the ring
$R(\Gamma_3)$ of Siegel modular forms.

\begin{maintheorem}\label{thmD}
\begin{enumerate}[label=(\alph*)]
\item The ring $R$ is the integral closure of $T$, and a finite $T$-module.
\item The ring $T$ is minimally generated by $18$ forms, and the ring
 $R(\Gamma_3)$ by $\chi_{18}$ and $18$ forms of weights 
$
4,6,10,12,12,14,16,16,18,20,20,22,22,24,24,26,28,30,
$ 
obtained from invariants of ternary quartics.
\end{enumerate}
\end{maintheorem}

This result allows us also to write down generators for the ring $R(\overline{\mathcal{M}}_3)$
of Teichm\"uller modular forms as $R(\overline{\mathcal{M}}_3)=R(\mathcal{A}_3)[\chi_9]$
with $\chi_9$ a square root of $\chi_{18}$, see \cite{CFG-Selecta}.

\medskip

For determining the generators we use a formula for the Hilbert series due to Runge (\cite{Ru2}).
We do not use the results of Tsuyumine. Alternatively, the result on the Hilbert series can also be  obtained
by using the filtration along $\delta_1$ as follows. 
The leading term along $\delta_1$ of a form in $R^{\ge\nu}_k$ is a tensor product 
of a covariant of a binary quintic and an elliptic modular form of weight $k+\nu$. 
For a Siegel modular form the genus~$2$ factor is 
the value at the marked Weierstrass point of a vector-valued form of level one, 
of weight $\Sym^\nu\otimes\det^k$; we call such leading terms \emph{level one}. 
A dictionary between these Weierstrass values and the Taylor coefficients of genus~$2$ forms 
along $\A_{1,1}$ bounds the level one leading terms. 
This can be used to determine the generating function of $R$ or to characterize the
elements of $T$ in $R$. This alternative approach was carried out, but
is quite involved and we refrain from giving the
details and just state the result.

\begin{maintheorem}\label{thmE}
For every even $\nu \geq 0$  the leading terms of elements of $T\cap R^{\ge\nu}$ 
are exactly the leading terms in $\mathrm{lead}_\nu(R^{\ge\nu})$ that are of level one. 
Consequently $J\in R$ lies in $T$ if and only if, after successively 
subtracting elements of $T$ with the same leading term, 
every leading term that occurs in orders $<8$ is of level one.
\end{maintheorem}

The result is a dimension formula purely in terms of dimension of spaces of elliptic modular forms.

\subsection{Acknowledgements.} The project of determining the ring of hyperelliptic modular forms
of genus three was halfway carried out when we started using AI to finish it. The help of
Claude was crucial for finding the generators. The second author thanks Alexis Kouvidakis for
discussions. He also thanks the Max-Planck-Institute for mathematics in Bonn and YMSC of Tsinghua University
for excellent working conditions.
\end{section}
\begin{section}{The moduli space of hyperelliptic curves of genus three}
In this section we fix a field $K$ of characteristic different from $2$ 
and omit it from notation.
We consider the moduli stack $\mathcal{H}_g$ of hyperelliptic curves of genus $g\geq 2$.
This is a Deligne-Mumford stack of dimension $2g-1$. Let $\overline{\mathcal{H}}_g$ be
the closure of $\mathcal{H}_g$ in $\overline{\mathcal{M}}_g$. Over ${\ZZ}[1/2]$
this stack is the stack of stable hyperelliptic curves in the sense of stable curves
$C \to S$ such that every geometric fibre is stable hyperelliptic (meaning that it
carries an involution, see Yamaki \cite{Yamaki}). Yamaki constructs a stack over ${\ZZ}$
such that its specialization to any characteristic is irreducible and carries
codimension $1$ (boundary) classes
$$
\xi_0,\xi_1,\ldots,\xi_{[(g-1)/2]} \quad 
\text{\rm and }\quad  \delta_1, \ldots, \delta_{[g/2]} \, .
$$
Moreover, by Cornalba's result (\cite{Cornalba}) the Hodge class $\lambda=c_1({\LL})$ 
can be expressed in these classes by the relation 
$$
(8g+4)\lambda = g\, \xi_0 + \sum_{j=1}^{[(g-1)/2]} 2(j+1)(g-j)\, \xi_j + \sum_{i=1}^{[g/2]} 
4i(g-i)\,  \delta_i \, . 
$$
Here the divisor $\Xi_0$, corresponding to $\xi_0$,
is a divisor that parametrizes (generically) irreducible singular hyperelliptic curves, while similarly
$\Xi_i$ with $i\geq 1$ (generically) parametrizes curves with two components, one of genus $i$
and one of genus $g-i-1$ intersecting in two points that are interchanged under the
hyperelliptic involution. The divisors 
$\Delta_i$ parametrize curves with two components, one of genus $i$
and one of genus $g-i$ intersecting in one point that is fixed under the hyperelliptic involution.
The pull back of $\delta_0$ via the natural map $j:\overline{\mathcal{H}}_g \to
\overline{\mathcal{M}}_g$ is
$$
j^*(\delta_0)=\xi_0+2\sum_{i=1}^{[(g-1)/2]} \xi_i \, .
$$
For $g=3$ the boundary $\overline{\mathcal{H}}_3-\mathcal{H}_3$ consists of three divisors $\Xi_0, \Xi_1, \Delta_1$
with the following 
relation between $\lambda$ and their classes in ${\rm Pic}_{\QQ}(\overline{\mathcal{H}}_3)$
\begin{equation}\label{eq:CH}
28\lambda = 3\, \xi_0 + 8 \, \xi_1 + 8 \, \delta_1 \, .
\end{equation}
Since $3\, \xi_0 + 8 \, \xi_1 + 8 \, \delta_1$ is the class of an effective divisor representing $28\lambda$
we deduce the existence of a modular form of weight $28$. 
Later we will fix it  by identifying it with $D^3$, with
$D$ the discriminant of binary octics.
\begin{corollary}
There exists a hyperelliptic modular form $\chi_{28} \in H^0(\Hb,{\LL}^{28})$ of weight $28$ with divisor $3\, \xi_0 + 8 \, \xi_1 + 8 \, \delta_1$.
\end{corollary}
The line bundle  ${\LL}$  is a pull back from the Satake compactification $\mathcal{A}_3^*$
via Namikawa's extension of the Torelli morphism 
and as a consequence ${\LL}$ is semi-ample and big on $\overline{\mathcal{H}}_3$.
Thus the ring $R$ is a finitely generated
domain. It is integrally closed as $\overline{\mathcal{H}}_3$ is a smooth 
Deligne-Mumford stack.
\medskip
\subsection{Some intersection numbers.}\label{ss:intersection-nos}
On the standard compactification $\tilde{\mathcal{A}}_3$ we have $\lambda_1^6=1/181440$
for the class $\lambda_1=c_1({\LL})$ on $\tilde{\mathcal{A}}_3$, see \cite{vdG-cycles}. 
On $\overline{\mathcal{M}}_3$ the class of the hyperelliptic locus equals 
$9\lambda-\delta_0-3\delta_1$ by a result of Harris (\cite{H-M}). 
Since the hyperelliptic locus is
given by $18\lambda_1-2D$ in $\tilde{\mathcal{A}}_3$ 
with $D=\tilde{\mathcal{A}}_3-\mathcal{A}_3$ the boundary divisor,
and the Torelli map $\mathcal{H}_3 \to \mathcal{A}_3$ is generically of degree $1$
we find
$$ 
{\deg}_{\overline{\mathcal{H}}_3} \lambda^5= 18\,  {\deg}_{\tilde{\mathcal{A}}_3}({\lambda_1^6}) =18/181440=1/10080=1/2^5\cdot 3^2 \cdot 5 \cdot 7 \, ,
$$
since $\lambda_1^5 D=0$.
This fits with the calculation of Faber (\cite{Faber}) on $\overline{\mathcal{M}}_3$
$$
\lambda^5_{\overline{\mathcal{H}}_3}= (9\lambda^6-3\lambda^5\delta_1 -\lambda_1^5\delta_0)_{\overline{\mathcal{M}}_3}= 9/90720.
$$
On $\overline{\mathcal{M}}_3$ we have
$$
\lambda^4 \delta_0 \overline{\mathcal{H}}_3= 9\lambda^5\delta_0-\lambda^4\delta_0^2-3\lambda^4\delta_0\delta_1=0-0-0=0
$$
and
$$
\lambda^4 \delta_1 \overline{\mathcal{H}}_3=9\lambda^5\delta_1-\lambda^4\delta_0\delta_1-3\lambda^4\delta_1^2=0-0+3/8640=1/2880 \, .
$$
We thus find in line with (\ref{eq:CH})
\begin{equation}\label{eq:2880}
{\deg}_{\overline{\mathcal{H}}_3}( \lambda^4\delta_1)= \frac{28}{8} {\deg}_{\overline{\mathcal{H}}_3} \lambda^5= 1/2880 \, ,
\end{equation}

\medskip
\subsection{Other descriptions of $\mathcal{H}_3$.}
There are other descriptions of $\mathcal{H}_3$. One is as a stack quotient (see \cite{vdG-K})
$$
\mathcal{H}_3 \cong [W_{8,-2}^0/({\rm GL}(W)/(\pm 1_W))]\, ,
$$
where $W$ is the standard $2$-dimensional representation of ${\rm GL}(2)$,
 $W_{8,-2}$
is ${\rm Sym}^8(W) \otimes \det(W)^{-2}$ and $W_{8,-2}^0$ is the Zariski open set of
polynomials with non-zero discriminant. Under this 
isomorphism the Hodge bundle 
corresponds to ${\rm Sym}^2(W)$ and the determinant of the Hodge bundle is $\det(W)^3$,
but we have to take into account that $-1_W$ acts trivially. For the center of ${\rm GL}(W)$
it means that the action is via squaring. So we should view $\det({\EE})$ as 
$\det(W)^{3/2}$ for the usual action of ${\rm GL}(W)$.

Alternatively, there is the description by Arsie-Vistoli \cite[Cor. 4.7]{A-V} as $$
\mathcal{H}_3 \cong
[U/{\rm PGL}_2 \times {\GG}_m]\, ,
$$ 
where an element $(A,t)$ acts on the open subset $U\subset {\rm Sym}^8(V)$
of octics with eight distinct roots via $(A,t) \cdot f=t^{-2}\det(A)^4 (f \circ A^{-1})$.

\medskip

\subsection{The coarse moduli space.}\label{tcms}
By associating to a hyperelliptic curve
its branch points on ${\PP}^1$ we get an identification of the coarse moduli
space of $\mathcal{H}_3$ with $M_{0,8}/\mathfrak{S}_8$ and by the use of admissible
covers this extends to an identification of 
$\widetilde{M}_{0,8}= \overline{M}_{0,8}/\mathfrak{S}_8$ with the coarse moduli space of $\Hb$.
Here $\mathfrak{S}_8$ is the permutation group of eight elements.
The boundary of $\overline{M}_{0,8}$ consist of boundary divisors $D_S$ indexed by a partition 
$S \sqcup S^c=\{1,\ldots,8\}$ with $2\leq \# S \leq 6$ and $D_S=D_{S^c}$. On $\widetilde{M}_{0,8}$ we have the boundary
divisors $B_j= \sum_{\# S=j} D_S$ for $j=2,3,4$ and the Picard group 
${\rm Pic}_{\QQ}(\overline{M}_{0,8})^{\mathfrak{S}_8}$ is freely generated by $B_2$, $B_3$ and $B_4$, see \cite{Keel}. 

Let $q: \overline{\mathcal{H}}_3\to \widetilde{M}_{0,8}$ the coarse moduli map, $p: \overline{M}_{0,8} \to \widetilde{M}_{0,8}$ the
quotient map. Since $p^*$ and $q^*$ identify ${\rm Pic}(\widetilde{M}_{0,8})\otimes {\QQ}$ with ${\rm Pic}(\overline{M}_{0,8})^{\mathfrak{S}_8}\otimes {\QQ}$ and with ${\rm Pic}(\overline{\mathcal{H}}_3) \otimes {\QQ}$ we may write $\pi^*$ for $p^* \circ (q^*)^{-1}$. 
We can pull back by $\pi^*$ although this is only defined for ${\QQ}$-classes.
We thus find for the pull back of 
the classes $\xi_0, \xi_1$ and $\delta_1$ to $\overline{M}_{0,8}$ and find
by analyzing automorphism groups
\begin{equation}\label{eq:pullbacks}
\pi^*\xi_0=2B_2,\qquad \pi^*\delta_1=\tfrac12 B_3,\qquad \pi^*\xi_1=B_4 .
\end{equation}
We use \eqref{eq:pullbacks} to measure orders: for a rational section $F$ of ${\LL}^k$ 
we have 
$$
{\rm ord}_{\delta_1}F=2\, {\rm ord}_{B_3}(\pi^*F), \quad {\rm ord}_{\xi_0}F=(1/2){\rm ord}_{B_2}(\pi^*F) \quad \text{and} \quad
{\rm ord}_{\xi_1}F={\rm ord}_{B_4}(\pi^*F)\, .
$$

\subsubsection*{F-curves}
For a partition $\{1,\dots,8\}=N_1\sqcup N_2\sqcup N_3\sqcup N_4$ 
the F-curve $F(N_1,\dots,N_4)$ is the image of $\overline M_{0,4}$ 
obtained by attaching fixed stable curves at the four points. Up to $\mathfrak{S}_8$ 
its class depends only on $(|N_1|,\dots,|N_4|)$. Its intersection 
numbers with the $B_j$ follow from Keel--McKernan \cite[Lemma~4.3]{KM}; 
together with $K=K_{\overline{M}_{0,8}}$ (Lemma~\ref{lem:classes}(c)) and $\lambda$ they are:
\begin{center}
\begin{tabular}{lrrrrrr}
$F$ & $B_2$ & $B_3$ & $B_4$ & $K$ & $\lambda$ & $K+B$\\
\toprule
$(1,1,1,5)$ & $3$ & $-1$ & $0$ & $-1$ & $\tfrac12$ & $1$\\
$(1,1,2,4)$ & $0$ & $2$ & $-1$ & $0$ & $0$ & $1$\\
$(1,1,3,3)$ & $1$ & $-2$ & $2$ & $0$ & $\tfrac12$ & $1$\\
$(1,2,2,3)$ & $-2$ & $1$ & $1$ & $1$ & $0$ & $1$\\
$(2,2,2,2)$ & $-4$ & $0$ & $3$ & $2$ & $0$ & $1$\\
\bottomrule
\end{tabular}
\end{center}
Here $B=B_2+B_3+B_4$ is the whole boundary. We know by \cite{KM} that $K_{\Mb}+B$ is ample on
$\Mb$.  

The class $\lambda$ is nef and big on $\Mb$: it is the pull-back of a semi-ample 
and big class on $\tilde{\mathcal{A}}_3$. 
The table shows that it is zero exactly on the $F$-curves $(1,1,2,4)$, $(1,2,2,3)$ and
$(2,2,2,2)$, where the underlying curves do not move, only the glueing changes.

\bigskip

Other ways to describe the moduli of hyperelliptic curves are via Hurwitz spaces
and via invariants of binary octics. We let $\mathcal{I}$ be the ring of invariants of 
binary octics. We refer to Section \ref{section:octics} for more details on this ring. It is a finitely
generated ring and we can consider the scheme ${\Proj}(\mathcal{I})$.

We have a composite morphism
\begin{equation}\label{eq:related-mod-spaces}
\varphi\colon\Mb\longrightarrow(\PP^1)^8/\!\!/\SL_2\longrightarrow \Proj 
\mathcal{I}=\PP({\rm Sym}^8(V))/\!\!/\SL_2,
\end{equation}
where the first map is the reduction morphism to the  GIT quotient 
(Kapranov \cite{Ka}, Hassett \cite[\S8]{Ha}) and the second is the quotient 
by $\mathfrak{S}_8$. It is an isomorphism over the locus of octics with 
distinct roots (modulo $\mathfrak{S}_8$), contracts $B_3$ onto the locus of 
octics with a triple root and contracts $B_4$ onto the strictly semistable 
point $[x^4y^4]$.

\end{section}
\begin{section}{Line bundles on our moduli space}
\subsection{${\QQ}$-classes.}
Let $H$ be the $\Q$-line bundle on $\Mb$ obtained by pulling back $\mathcal O(1)$ along the
morphism $\varphi$ defined in \ref{eq:related-mod-spaces}.
We let $\overline{\mathcal{H}}_{3,2}$ be the Hurwitz space of admissible double
covers of genus $3$ with $8$ ordered branch points and $\overline{\mathcal{H}}_{3,2}^n$
be its normalization which is smooth as a stack. We have morphisms
$$
\overline{\mathcal{H}}_{3,2}^n \longrightarrow \Mb \xrightarrow{p} \Mt 
\xrightarrow{\tilde{\varphi}} {\PP}({\rm Sym}^8(V))/\!\!/\SL_2
$$ 
and 
$$
[\overline{\mathcal{H}}_{3,2}^n/\mathfrak{S}_8] \longrightarrow \Hb \xrightarrow{q} \Mt\, .
$$
We use these maps to analyze divisor classes with rational coefficients.
\begin{lemma}\label{lem:classes}
On $\Mb$, we have the following relations in $\Pic_{\Q}(\Mb)^{\mathfrak{S}_8}$ 
\begin{enumerate}[label=(\alph*)]
\item $14\lambda=3B_2+2B_3+4B_4$;
\item $14H=\varphi^*\divv D=2B_2+6B_3+12B_4$, and 
$\lambda=\tfrac32H-\tfrac12B_3-B_4$, i.e.\ $\lambda=\tfrac32 H-\delta_1-\xi_1$;
\item $K_{\Mb}=\tfrac17(-2B_2+B_3+2B_4)=\lambda-\tfrac12 B_2$.
\end{enumerate}
\end{lemma}

\begin{proof}
(a) Substitute \eqref{eq:pullbacks} into \eqref{eq:CH}: $28\lambda=6B_2+4B_3+8B_4$.
Alternatively, For degree $2$ covers with $b=8$ branch points, \cite[Thm.~1.1]{vdG-K2023} 
gives, in terms of the orbifold boundary classes $\delta_{k,\mu}$ of the Hurwitz space,
\[
\lambda=\tfrac3{14}\,\delta_{2,(1,1)}+\tfrac27\,\delta_{3,(2)}+\tfrac27\,\delta_{4,(1,1)} .
\]
The pull-back of $B_k$ is $m(\mu)\,\delta_{k,\mu}$, so on $\Mb$ this reads 
$\lambda=\tfrac3{14}B_2+\tfrac17B_3+\tfrac27B_4$; 

(b) Along a curve transverse to $D_S$ at a general point, with $|S|=j$, 
the $j$ roots indexed by $S$ come together linearly in the transverse parameter, 
so the discriminant $D=\prod_{i<i'}(r_i-r_{i'})^2$ vanishes to order $2\binom j2=2,6,12$ 
for $j=2,3,4$. This gives $\varphi^*\divv D=2B_2+6B_3+12B_4$; it equals $14H$ since 
$D\in \mathcal{I}$ has degree $14$. Then
\[
\lambda-\tfrac32H=\tfrac1{14}(3B_2+2B_3+4B_4)-\tfrac3{14}(B_2+3B_3+6B_4)=-\tfrac12B_3-B_4,
\]
which is $\pi^*(-\delta_1-\xi_1)$ by \eqref{eq:pullbacks}.

(c) By Keel--McKernan \cite[Lemma~3.5]{KM} we have
 $K_{\overline M_{0,n}}=\sum_{j\ge2}\bigl(\tfrac{j(n-j)}{n-1}-2\bigr)B_j$; 
for $n=8$ the coefficients are $-\tfrac27,\tfrac17,\tfrac27$. 
Then $\lambda-\tfrac12B_2=\tfrac1{14}(-4B_2+2B_3+4B_4)=K_{\Mb}$.
\end{proof}

In $\Mb$ we let $D_{a,b}$ be the boundary divisor that parametrizes stable curves 
with two components, one component contains two points labeled $a,b$ and the 
intersection point $p$ with the other component, that contains six other marked points.
We have $D_{a,b} \cong \overline{M}_{0,7}$. (Note the difference with $D_{\{a,b\}}$ as defined in 
Section \ref{tcms}.) 
We define a curve $F$ in $D_{a,b}$ by letting 
$p$ run on the component with the six fixed points.

\begin{lemma}\label{lem:prep-auto} For $F$ we have the folloing intersection numbers.
\begin{enumerate}[label=(\alph*)]
\item  We have 
 $\lambda\cdot F=0$, $H\cdot F=2$, $B_2\cdot F=-4$, $B_3\cdot F=6$, $B_4\cdot F=0$, and these curves cover $B_2$.
\item Let $C\subset D_{S}$, $|S|=4$, $D_S\cong\overline M_{0,5}\times\overline M_{0,5}$, 
be a curve along which the node moves in one factor, all other points fixed. Then $\lambda\cdot C=0$, $H\cdot C=0$, $B_2\cdot C=0$, $B_3\cdot C=4$, $B_4\cdot C=-2$, and these curves cover $B_4$.
\end{enumerate}
\end{lemma}
\begin{proof}
(a) The curve $F$ is a fibre of the forgetful map 
$\overline M_{0,7}\to\overline M_{0,6}$ on the second factor of 
$D_{\{a,b\}}\cong\overline M_{0,3}\times\overline M_{0,7}$. The moving point meets each of the six fixed 
points once; each such collision lies on a divisor $D_{\{a,b,c\}}\subset B_3$, so $B_3\cdot F=6$. 
The normal bundle of $D_{\{a,b\}}$ restricts to $-\psi$ of the moving point, of degree $-(6-2)=-4$ 
on the fibre, so $B_2\cdot F=-4$; the curve $F$ meets no other component of $B_2$ or $B_4$. 
On the hyperelliptic side the normalisation (a fixed curve of genus two) is constant and only the 
pair of points that form the node moves, so $\lambda$ is trivial on $F$.
Finally $H\cdot F=\tfrac17(-4+18)=2$ by Lemma~\ref{lem:classes}(b).

(b) Analogously: four collisions, each on a divisor in $B_3$; normal degree $-(5-3)=-2$; 
$\lambda$ is trivial since both genus~$1$ components are fixed; $\varphi$ contracts 
$D_S$ to a point, so $H\cdot C=0$.
\end{proof}

\begin{corollary}[Automatic vanishing]\label{cor:automatic}
Let $L$ be an $\mathfrak{S}_8$-invariant line bundle on $\Mb$ and $\sigma$ a non-zero
 $\mathfrak{S}_8$-invariant section of $L$.
Then with $C$ as in Lemma \ref{lem:prep-auto}
$$
\ord_{B_3}\sigma\ge m \quad \text{implies}  \quad \ord_{B_2}\sigma\ge (6m-L\cdot F)/4 \quad \text{and}\quad
\ord_{B_4}\sigma\ge (4m-L\cdot C)/2.
$$
In particular a section of ${\LL}^k$ vanishing to order $\ge2m$ along $\delta_1$ vanishes to order $\ge\lceil 3m/2\rceil$ along $B_2$ and to order 
$\ge 2m$ along $B_4$.
\end{corollary}
\begin{proof}
Let $i=\ord_{B_2}\sigma$ (the same on every component of $B_2$, by invariance). 
Then $\sigma$ is a section of $L(-mB_3-iB_2)$ that does not vanish identically on $B_2$, 
hence not on a general $F$. Since $F\not\subset B_3$, the restriction is a nonzero section 
on $F\cong\PP^1$, so $\deg L(-mB_3-iB_2)|_F=L\cdot F-6m+4i\ge 0$. 
The second statement is proved in the same way with $C$.

For the final statement apply this with $L={\LL}^k$ with class $k\lambda$ and $\ord_{B_3}\sigma\ge m$ 
(i.e.\ $\ord_{\delta_1}\ge2m$): $\lceil 6m/4\rceil=\lceil3m/2\rceil$ and $\lceil4m/2\rceil=2m$.
\end{proof}

\subsection{Integral classes.}
The bundles (or their classes)  $\lambda$, $H$ and $K$ were so far written as $\Q$-linear 
combinations of $B_2,B_3,B_4$. For the vanishing theorems of Section 
\ref{sec:CM} 
we need honest $\mathfrak{S}_8$-linearised line bundles on $\Mb$ whose invariant sections are 
the modules $R^{\ge 2m}$. They are defined without reference to the stack $\Hb$.

First we remark that $\Pic(\Mb)$ is free of finite rank and 
numerical equivalence coincides with linear equivalence \cite{Keel}.
We will use the reduction morphism
$$
\varphi_1\colon\Mb\to(\PP^1)^8/\!\!/\SL_2\, .
$$ 
We will adapt for $k$ even the line bundle $H_1^{3k/2}$ with $H_1=\varphi_1^*(\mathcal{O}(1))$ 
by requiring the amount of vanishing 
along $B_2$, $B_3$ and $B_4$ that each element in $R^{\geq m}_k$ has anyway
so that we do not lose sections (see Corollary \ref{cor:automatic}), but such that the class becomes of the form
 $n\lambda$ or $K+n\lambda$. 

\begin{lemma}\label{lem:integral}
(a) The line bundle $\mathcal O(1)^{\boxtimes 8}$ on $(\PP^1)^8$, with its $\SL_2$-linearisation, 
descends to a line bundle $\Lambda$ on $(\PP^1)^8/\!\!/\SL_2$. 
Put $H_1=\varphi_1^*\Lambda$, where $\mathfrak{S}_8$ acts on $H_1$ by permuting the factors. 
Then  $H_1$ has numerical class $H$ and the $\mathfrak{S}_8$-invariant sections of 
$H_1^{\otimes d}$ over $M_{0,8}$ 
are the elements of degree $d$ in $\mathcal{I}[D^{-1}]$. 
\newline
(b) For $k$ even  and $m\in\Z$ put $b_2(m)=\max(0,\lceil3m/2\rceil)$, $b_4(k,m)=\max(0,k+2m)$ and
define 
\[
\mathcal L_{k,m}=H_1^{\otimes 3k/2}\bigl(-(\tfrac k2+m)B_3-b_2(m)B_2-b_4(k,m)B_4\bigr)\, .
\]
Then this is an $\mathfrak{S}_8$-linearised line bundle.
\\
(c) 
Let $K$ carry its canonical linearisation and $\mathrm{sgn}$ be the sign
character of $\mathfrak{S}_8$. 
We have the isomorphisms of  $\mathfrak{S}_8$-linearised line bundles 
\[
\mathcal L_{k,1}\cong K\otimes\mathcal L_{k-8,0}\otimes\mathrm{sgn},\qquad \mathcal L_{k,2}\cong\mathcal L_{k-14,0}\otimes\mathrm{sgn},\qquad\mathcal L_{k,3}\cong K\otimes\mathcal L_{k-22,0},
\]
The numerical class of $\mathcal L_{k,0}$ is $k\lambda$.
\end{lemma}

\begin{proof}
(a) By Kempf's descent lemma \cite[Thm.~2.3]{DN} a linearised line bundle descends 
to the good quotient if and only if the stabiliser of every point with closed orbit 
in the semistable locus acts trivially on its fibre. For a stable point the 
stabiliser is $\{\pm1\}$, acting by $(-1)^8=1$. A strictly semistable point with 
closed orbit has four coordinates equal to $p$ and four equal to $q\neq p$; 
its stabiliser is the torus fixing $p$ and $q$, which acts on the fibre with weight 
$4-4=0$. The coefficients of $\prod_i(x_iy-y_ix)$ are symmetric of multidegree 
$(1,\dots,1)$, and the $\mathfrak{S}_8$-symmetric $\SL_2$-invariants of multidegree 
$(d,\dots,d)$ regular on the locus of distinct points are the elements of 
$(I[D^{-1}])_d$. The orders of a section of $H_1^{\otimes d}$ along the 
$D_S$ are computed from curves in octic space as in the proof of 
Lemma~\ref{lem:classes}(b); in particular $D$, as a section of 
$H_1^{\otimes14}$, has divisor $2B_2+6B_3+12B_4$, so $H_1\equiv H$.

(b) This is obvious by (a) and the fact that the $B_j$ are 
$\mathfrak{S}_8$-invariant Cartier divisors.

(c) The group 
$\Pic(\Mb)$ is free and the intersection pairing identifies it with the 
dual of the group of curves modulo numerical equivalence \cite[Thm.~1]{Keel}, 
so two line bundles with the same numerical class are isomorphic, and two 
linearisations of the same line bundle differ by a character of 
$\mathfrak{S}_8$, 
i.e.\ by $1$ or $\mathrm{sgn}$. The character is the one by which $\mathfrak{S}_8$ 
acts on a nowhere vanishing section of the (trivial) quotient bundle. Two such sections
can be  given, a square root of the discriminant and a canonical form.

{\bf 1)} Set $V=\prod_{i<j}(x_iy_j-x_jy_i)$, of multidegree $7$, alternating, with $V^2=D$; 
it vanishes to order $\binom j2=1,3,6$ along $B_2,B_3,B_4$, 
so $H_1^{\otimes7}(-B_2-3B_3-6B_4)\cong\mathrm{sgn}$;

{\bf 2)} A canonical form. On $\PP^1$ with coordinates $(x:y)$, 
the expression $x\,dy-y\,dx$ 
is a nowhere vanishing section of 
$\Omega^1_{\PP^1}(2)$, so $\Omega=\bigwedge_{i=1}^8(x_i\,dy_i-y_i\,dx_i)$ is a 
nowhere vanishing section of $K_{(\PP^1)^8}\otimes\mathcal O(2,\dots,2)$, 
invariant under $\SL_2$. Let $v_1,v_2,v_3$ be the vector fields on $(\PP^1)^8$ 
generating the action of $\mathfrak{sl}_2$, and 
$\Omega_0=\iota_{v_3}\iota_{v_2}\iota_{v_1}\Omega$ obtained by contracting. 
This $5$-form is $\SL_2$-invariant 
and killed by contraction with the $v_a$, so it descends to the quotient of the locus 
of eight distinct points, i.e.\ to $M_{0,8}$, as a section of $K\otimes H_1^{\otimes2}$; 
it vanishes nowhere there, because the $v_a$ are linearly independent at every point 
with at least three distinct coordinates. So its divisor on $\Mb$ is supported on the 
boundary, and by $\mathfrak{S}_8$-invariance it is $a_2B_2+a_3B_3+a_4B_4$. Its class is 
$K+2H=B_3+2B_4$ (Lemma~\ref{lem:classes}), and $B_2,B_3,B_4$ are linearly independent, 
so the divisor is $B_3+2B_4$ (a form vanishing to order $|S|-2$ along $D_S$). 
A transposition of two factors changes the sign of $\Omega$ and commutes with the $v_a$, 
so $\mathfrak{S}_8$ acts on $\Omega_0$ by $\mathrm{sgn}$. 
Hence $K\otimes H_1^{\otimes2}\cong\mathcal O(B_3+2B_4)\otimes\mathrm{sgn}$,
that is, $K\cong H_1^{\otimes-2}(B_3+2B_4)\otimes\mathrm{sgn}$.

Then we find using the section $V^2$
$$
\begin{aligned}
\mathcal L_{k,1}\otimes\mathcal L_{k-8,0}^{-1}&= H_1^{\otimes12}(-2B_2-5B_3-10B_4)
=K\otimes H_1^{\otimes14}(-2B_2-6B_3-12B_4)\otimes\mathrm{sgn}\\
&=K\otimes\mathrm{sgn}\\
\end{aligned}
$$ 
Similarly using $V^3$
$$
\mathcal L_{k,2}\otimes\mathcal L_{k-14,0}^{-1}=
H_1^{\otimes21}(-3B_2-9B_3-18B_4)\cong\mathrm{sgn}
$$ 
and with $V^5$
$$
\begin{aligned}
\mathcal L_{k,3}\otimes\mathcal L_{k-22,0}^{-1}&=
H_1^{\otimes33}(-5B_2-14B_3-28B_4)=K\otimes H_1^{\otimes35}(-5B_2-15B_3-30B_4)\otimes\mathrm{sgn}\\
&\cong K \, .
\end{aligned}
$$ 
Finally $\mathcal L_{k,0}\equiv\frac{3k}2H-\frac k2B_3-kB_4=k\lambda$ by Lemma~\ref{lem:classes}(b).
\end{proof}

\begin{remark}
In particular ${\LL}$ is not itself an integral line bundle on $\Mb$, 
but $\mathcal L_{k,0}$ is, for every even $k$, and 
$\mathcal L_{k,0}\otimes\mathcal L_{k',0}=\mathcal L_{k+k',0}$. 
Below, statements such as ``$H^p(K+j\lambda)=0$'' (where $\lambda$ is used for ${\LL}$) refer to the 
integral bundles of Lemma~\ref{lem:integral}; the vanishing 
theorems only use their numerical classes, and the linearisations 
matter only for the invariant parts.
\end{remark}

\begin{remark}[Cornalba's class $\zeta$]\label{rem:zeta}
Cornalba \cite{Cornalba} defines a class $\zeta\in\Pic(\Hb)$ as the push-down of $(g+1)\omega_\pi-(g-1)W$
on the universal curve (with $W$ the Weierstrass divisor), corrected over the boundary so as to be trivial
on every fibre; for $g=3$ it is divisible by $2$, and $\zeta'=\zeta/2$, $\xi_0,\xi_1,\delta_1$
generate $\Pic(\Hb)$ with the single relation $28\zeta'=\xi_0+12\xi_1+12\delta_1$, while $\lambda=3\zeta'-\xi_1-\delta_1$. Comparing with Lemma~\ref{lem:classes}(b) via \eqref{eq:pullbacks}, we see
\[
\pi^*\zeta=2\pi^*\zeta'=H=\tfrac17(B_2+3B_3+6B_4),
\]
the class of $H_1=\varphi_1^*\Lambda$, see Lemma \ref{lem:integral}. So $\zeta$ is the GIT polarisation $\mathcal O(1)$ of the space of octics: an invariant of degree $d$ is a section of $\zeta^{\otimes d}$, and the relation $28\zeta'=14\zeta$ is the divisor of $D$, $14H=2B_2+6B_3+12B_4$. On the open part, where $\lambda$ is the character $t^3$ (Lemma~\ref{lem:open}), $\zeta'$ is the character $t$.
\end{remark}
\end{section}
\begin{section}{Description in terms of invariants of binary octics}\label{section:octics}
\subsection{The ring of invariants of binary octics}
If we write the general binary
octic as $f=a_0x_1^8+a_1x_1^7x_2+\cdots + a_8x_2^8$, then an invariant of degree $d$
is a homogeneous polynomial in $a_0,\ldots,a_8$ invariant under the action of ${\rm SL}_2$.
The invariants form an algebra $\mathcal{I}$ that is graded by the degree. 
The algebra of invariants of binary octics
is (for characteristic $0$ or $> 7$) generated by nine invariants
$ J_2,J_3,\ldots,J_{10} $
of degree $\deg(J_i)=i$ as proven by Shioda \cite{Shioda}. It is a unique factorization
domain and the discriminant $D$ of $f$ is a prime element of degree $14$. 
The Poincar\'e series is given by
$$
P(t)= \frac{1+t^8+t^9+t^{10}+t^{18}}{(1-t^2)(1-t^3)(1-t^4)(1-t^5)(1-t^6)(1-t^7)} 
\eqno(4)
$$
and this starts with
$$
1+t^2+t^3+2\, t^4+2\, t^5+ 4\, t^6 +4\, t^7 +7\, t^8 +8\, t^9 +12\, t^{10} + 13\, t^{11}+20\, t^{12} +\ldots
$$
The ring of covariants of binary octics is generated by $69$ covariants.
References are Shioda \cite{Shioda} and Popoviciu-Draisma (\cite[pp.\ 56-58]{P-D}).
We use the following nine generators. We have the transvectants (for the definition 
we refer to (\ref{eq:transvectant})), see \cite[Section 4.7, last table]{P-D},
$$
c_1=(f,f)_6, \quad c_2=(f,c_1)_4, \quad c_3=(f,f)_4, \quad c_4=(f,f)_2, \quad 
c_5=(c_1,c_1)_2, \quad c_6=(c_2,c_2)_2.
$$
and we use these to define the invariants
$$
\begin{array}{ll}
 J_2 = 140\, (f, f)_8 &
 J_3 = (137200/3)\, (f, c_3)_8 \\
 J_4 = 3687936\, (c_1, c_1)_4 &
 J_5 = 43025920\, (c_1, c_2)_4 \\
 J_6 = 17348050944\, (c_5, c_1)_4 &
 J_7 = 202393927680 \, ((c_1, c_2)_2, c_1)_4 \\
 J_8 = 7083787468800\, ((c_1, c_2)_2, c_2)_4 &
 J_9 = (82644187136000/3)\, (c_6, c_2)_4 \\
 J_{10} = 33322136253235200\, (c_5,c_6)_4 & \\
\end{array}
$$

\begin{definition}[Primitive normalisation]\label{def:primitive}
The \emph{content} of a non-zero invariant $P\in \mathcal{I}$ with rational coefficients 
is the positive rational number $c(P)$ such that $P/c(P)$ is an integral polynomial in 
$a_0,\dots,a_8$ whose coefficients have greatest common divisor $1$. 
By Gauss's lemma $c(PQ)=c(P)c(Q)$. All named octic invariants in this paper 
($J_d$, $D$, the six invariants of Definition~\ref{def:a} and the $26$ generators 
of Table~\ref{tab:generators}) are \emph{primitive}, i.e.\ have content $1$; 
for the forms in $R$ the remaining sign is fixed in Definition~\ref{def:sign}. 
For an invariant $P$ we write 
$$
[P]=\pm P/c(P)
$$ 
for the primitive invariant with this sign.
\end{definition}

\subsection{The $\delta_1$-valuation}
The stack description of $\mathcal{H}_3$ and the interpretation of ${\LL}$ 
obtained in the preceding sections now imply the following lemma.

\begin{lemma}\label{lem:open}
We have $H^0(\mathcal{H}_3, {\LL}^k)=(0)$ for $k$ odd and for $k$ even we have the identification
$$
H^0(\mathcal{H}_3,{\LL}^k)=\{ J/D^m: m\geq 0, \, J \in \mathcal{I}_{3k/2+14m}\}\, .
$$
\end{lemma} 
Of course, we want the sections that extend to $\overline{\mathcal{H}}_3$.
For this we begin by defining an order on the ring of invariants $\mathcal{I}$.
Recall that $\mathcal{I}=\oplus \mathcal{I}_d$ is graded by the degree.
\begin{definition}\label{def:v}
Let $g=g(x,y)$ be a binary quintic with distinct roots, none at $x=0$, and 
$u,v\in\C$ with $4u^3+27v^2\ne0$. Consider the family of octics
\begin{equation}\label{eq:family}
f_s(x,y)=g(x,y)\,\bigl(x^3+s^2u\,xy^2+s^3v\,y^3\bigr),\qquad s\in\C .
\end{equation}
For $J\in \mathcal{I}_d$ let $\mu(J)$ be the order of vanishing of $J(f_s)$ 
at $s=0$ for generic $(g,u,v)$, and put
\[
\vd(J)=2\mu(J)-\tfrac23 d .
\]
This defines a valuation on $\mathcal{I}$. For $k$ and $\nu$ even we put
\[
R^{\ge\nu}_k=\{J\in \mathcal{I}_{3k/2}:\ \vd(J)\ge\nu\},\qquad R^{\ge\nu}=\bigoplus_k R^{\ge\nu}_k,
\]
and for $\nu$ even we 
put 
$$
B(\nu)_k=R^{\ge\nu}_k/R^{\ge\nu+2}_k\, .
$$ 
Write $R_k=R^{\ge0}_k$ 
until Theorem~\ref{prop:octic} justifies the notation.
\end{definition}

The cubic factor of $f_s$ has the roots $se_1,se_2,se_3$, where $e_i$ 
are the roots of $x^3+ux+v$; if $V$ is the vector space generated by $x,y$
the expression $f_s$ defines a curve in $V_8={\rm Sym}^8(V)$ 
 along which 
three roots come together linearly in $s$, at a point distinct from the 
roots of $g$. For $J\in \mathcal{I}_{3k/2}$ we have $\vd(J)=2\mu(J)-k\in 2\Z$. 
The function $\vd$ is a valuation on the graded fraction field of $\mathcal{I}$: 
$\vd(J_1J_2)=\vd(J_1)+\vd(J_2)$ and  $\vd(J_1+J_2)\ge\min (v(J_1),v(J_2))$. 
An example is: $\mu(D)=6$ (only the three pairs among $se_1,se_2,se_3$ contribute), 
so $\vd(D)=12-28/3=8/3$ and $\vd(\chi_{28})=8$.

\medskip 

We can use the following criterion for invariants to belong to $R$.

\begin{lemma}\label{lem:exactmu}
Let $J\in \mathcal{I}_d$ and $N=\lceil d/3\rceil$. Then $\vd(J)\ge0$ if and only if
\[
J(a_0,a_1,a_2,1,0,1,s\,a_6,s^2a_7,s^3a_8)\equiv0\pmod{s^N}
\] 
holds in $\Q[a_0,a_1,a_2,a_6,a_7,a_8][s]$.
\end{lemma}
\begin{proof}
Since $\vd(J)=2\mu(J)-\tfrac23d$, we have $\vd(J)\ge0$ if and only if $\mu(J)\ge N$. Write $a(s)=(a_0,\dots,a_5,sa_6,s^2a_7,s^3a_8)$ and $f_s$ for the corresponding octic, $a_0,\dots,a_8$ being indeterminates; put $K=\Q(a_0,\dots,a_8)$. The proof has three steps.

\emph{Step 1:} We express $\mu(J)$ in terms of the order in $s$ by showing $\mu(J)=\ord_sJ(f_s)$.
Let $\Phi(g,u,v,s)=J\bigl(g\cdot(x^3+s^2u\,xy^2+s^3v\,y^3)\bigr)$, 
a polynomial in the coefficients of the quintic $g$, in $u$, $v$ and $s$. 
By the definition of $\mu=\mu(J)$ the coefficients of $s^j$, $j<\mu$, 
vanish identically, so $\Phi=s^\mu\Psi$ with $\Psi$ a polynomial and $\Psi(g,u,v,0)\not\equiv0$.

Now we blow up in order to factor $f_s$. Substituting $x=st$, $y=1$ gives
\[
s^{-3}f_s(st,1)=\bigl(a_5t^3+a_6t^2+a_7t+a_8\bigr)+\sum_{i\le4}a_is^{5-i}t^{8-i}\in K[t][[s]] .
\]
At $s=0$ this is a cubic with three simple roots, so by Hensel's lemma 
it has three roots $t_1(s),t_2(s),t_3(s)$ in $\overline K[[s]]$. Hence $f_s=g_s\cdot c_s$ with
\[
c_s=\prod_i\bigl(x-st_i(s)\,y\bigr)=x^3+\gamma_1x^2y+\gamma_2xy^2+\gamma_3y^3,\qquad \gamma_j\in s^jK[[s]]
\]
(the $\gamma_j$ are symmetric in the $t_i$), and $g_s\in K[[s]][x,y]$ a quintic with 
$g_0=\sum_{i\le5}a_ix^{5-i}y^i$ (division by the monic $c_s$). The substitution 
$x\mapsto x-\tfrac13\gamma_1y$ has coefficients in $K[[s]]$ and does not change $J$. 
It turns $c_s$ into $x^3+s^2u(s)\,xy^2+s^3v(s)\,y^3$ with $u,v\in K[[s]]$, 
since the new coefficients of $xy^2$ and $y^3$ are $\gamma_2-\tfrac13\gamma_1^2\in s^2K[[s]]$ 
and $\gamma_3-\tfrac13\gamma_1\gamma_2+\tfrac2{27}\gamma_1^3\in s^3K[[s]]$. 
It turns $g_s$ into a quintic $\tilde g_s$ with $\tilde g_0$. Therefore
\[
J(f_s)=\Phi\bigl(\tilde g_s,u(s),v(s),s\bigr)=s^\mu\,\Psi\bigl(\tilde g_s,u(s),v(s),s\bigr),
\]
and the last factor is a unit in $K[[s]]$: its value at $s=0$ is $\Psi(g_0,u(0),v(0),0)$, 
which is non-zero because $(g_0,u(0),v(0))$ is a generic point. 
Indeed $g_0$ is the generic quintic 
(with $g_0(0,1)=a_5\ne0$), and $x^3+u(0)x+v(0)$ is the centered form 
of the generic cubic 
$x^3+(a_6x^2+a_7x+a_8)/a_5$. So $\ord_sJ(f_s)=\mu$, and $\vd(J)\ge0$ if and only if 
$J(a(s))\equiv0\pmod{s^N}$ in $\Q[a_0,\dots,a_8][s]$.

\emph{Step 2: one may take $a_4=0$.} Suppose $J(c_0,c_1,c_2,c_3,0,c_5,sc_6,s^2c_7,s^3c_8)\equiv0\pmod{s^N}$ 
as a polynomial identity in the $c_i$ and $s$. The substitution $y\mapsto y+\beta x$ changes the 
coefficients $a(s)$ into $b_j=\sum_{i\ge j}\binom ij\beta^{i-j}a(s)_i$ and does not change $J$. Here
\[
b_4=a_4+5\beta a_5+s\bigl(15\beta^2a_6+35s\beta^3a_7+70s^2\beta^4a_8\bigr),
\]
so by Hensel's lemma ($\partial b_4/\partial\beta=5a_5\ne0$ at $s=0$) there is 
$\beta\in K[[s]]$ with $b_4=0$. For this $\beta$ we have $b_6\in sK[[s]]$, $b_7\in s^2K[[s]]$ 
and $b_8\in s^3K[[s]]$. Substituting $c_i=b_i$ for $i\le5$ and $c_i=s^{-(i-5)}b_i$ 
for $i\ge6$ into the polynomial identity gives 
$J(a(s))=J(b)\equiv0\pmod{s^N}$ in $K[[s]]$, hence in $\Q[a][s]$. The converse is the specialisation $a_4=0$.

\emph{Step 3: one may take $a_3=a_5=1$.} The monomials of $J(c_0,c_1,c_2,c_3,0,c_5,sc_6,s^2c_7,s^3c_8)$ 
satisfy $\sum_ie_i=d$ (homogeneity) and $\sum_i ie_i=4d$ (isobaric weight), and the exponent of 
$s$ is $e_6+2e_7+3e_8$. Given $e_0,e_1,e_2,e_6,e_7,e_8$, the two equations $e_3+e_5=\dots$ 
and $3e_3+5e_5=\dots$ determine $e_3,e_5$, because $\det\begin{psmallmatrix}1&1\\3&5\end{psmallmatrix}=2\ne0$. 
So setting $c_3=c_5=1$ maps distinct monomials to distinct monomials, 
and the congruence holds with $c_3=c_5=1$ if and only if it holds in general.
\end{proof}

We now identify invariants in terms of the line bundles defined above.

\begin{proposition}\label{prop:orders}
For $k$ even and $d=3k/2$, we view 
$J\in \mathcal{I}_d$ as an $\mathfrak{S}_8$-invariant section 
of $H_1^{\otimes d}$ on $\Mb$. Then we have the following.
\begin{enumerate}[label=(\alph*)]
\item $\ord_{B_3}J=\mu(J)=\tfrac k2+\tfrac12\vd(J)$ and $\ord_{B_2}J=2\ord_{\{D=0\}}J$. 
A rational section $J/D^m$ with $J\in I_{d+14m}$, $m\ge0$, is regular along $B_2$ 
if and only if $D^m\mid J$.
\item If $\vd(J)\ge2m$, then $\ord_{B_2}J\ge\lceil3m/2\rceil$ and $\ord_{B_4}J\ge k+2m$. 
In particular $D^j\mid J$ if $\vd(J)\ge2j$ and $j\in\{1,2,3\}$.
\item For $m\ge-1$ and $k+2m\ge0$, we have $H^0(\Mb,\mathcal L_{k,m})^{\mathfrak{S}_8}=R^{\ge2m}_k$.
\item For $m\ge0$, we have $H^0(\Hb,{\LL}^{\otimes k}(-2m\,\delta_1))=R^{\ge2m}_k$, 
and the order along $\delta_1$ of $J\in R_k$ is $\vd(J)$.
\end{enumerate}
\end{proposition}

\begin{proof}
(a) The family \eqref{eq:family} is a curve transverse to $B_3$ at a general point, 
with parameter $s$, so $\ord_{B_3}J=\mu(J)$, which is $\tfrac k2+\tfrac12\vd(J)$ 
by Definition~\ref{def:v}. 

For $B_2$, let $e=\ord_{\{D=0\}}J$ be the largest integer such that $D^e$ divides $J$ in $\C[{\rm Sym}^8V]=
\C[a_0,\ldots,a_8]$; 
since $D$ is irreducible we can write  $J=D^eJ'$ with $J'$ not identically zero on the 
hypersurface $\{D=0\}$. The components of $B_2$ are permuted transitively by $\mathfrak{S}_8$, 
so it suffices to consider the component $D_{\{1,2\}}$ of $B_2$. Its generic point maps to the 
generic point of $\{D=0\}$ (octics with exactly one double root), and a transverse curve 
is given by letting the roots $\rho_1,\rho_2$ collide linearly, $\rho_1-\rho_2=t$, 
with the other roots fixed and distinct. Along it $D$ vanishes to order exactly $2$ in $t$ 
(the factor $(\rho_1-\rho_2)^2$), and $J'$ does not vanish at $t=0$ for a general choice 
of the remaining roots. Hence $\ord_{B_2}J=2e$.

For a rational section $J/D^m$ ($J\in \mathcal{I}_{d+14m}$, $m\ge0$) this gives 
$\ord_{B_2}(J/D^m)=2(e-m)$. So $J/D^m$ is regular along $B_2$ if and only if 
$e\ge m$, that is,  $D^m$ divides $J$; the quotient $J/D^m$ is then a polynomial, 
and it is $\SL_2$-invariant because $J$ and $D$ are.

(b) Apply Corollary~\ref{cor:automatic} with $L=H_1^{\otimes d}$, for which 
$L\cdot F=2d=3k$ and $L\cdot C=0$, and $\ord_{B_3}J\ge\tfrac k2+m$: 
it gives $\ord_{B_2}J\ge(3k+6m-3k)/4=3m/2$ and $\ord_{B_4}J\ge 2(\tfrac k2+m)=k+2m$. 
By (a), $e=\ord_{\{D=0\}}J$ is an integer with $2e\ge3j/2$, 
so $e\ge\lceil3j/4\rceil=j$ for $j=1,2,3$; as $D$ is irreducible in 
$\C[{\rm Sym}^8(V)]$, we have $D^j\mid J$, and the quotient is invariant.

(c) An $\mathfrak{S}_8$-invariant section of $\mathcal L_{k,m}$ is, on $M_{0,8}$, 
an element $J/D^{m'}$ of $(\mathcal{I}[D^{-1}])_d$ (Lemma~\ref{lem:integral}(a)) 
without poles along $B_2$; by (a) it lies in $\mathcal{I}_d$. Its order along $B_3$ is 
$\ge\tfrac k2+m$, i.e.\ $\vd(J)\ge2m$. Conversely, for $J\in R^{\ge2m}_k$ 
the orders along $B_2$ and $B_4$ required by $\mathcal L_{k,m}$ are those of (b).

(d) A rational section of ${\LL}^k$ on the normal stack $\Hb$ is regular if and 
only if its divisor is effective, and this may be checked after pull-back to $\Mb$ 
measuring orders by \eqref{eq:pullbacks}: 
$\ord_{\delta_1}=2\ord_{B_3}$, $\ord_{\xi_0}=\frac12\ord_{B_2}$, $\ord_{\xi_1}=\ord_{B_4}$. 
On the open part, ${\LL}^k$ corresponds to $H_1^{\otimes d}$ (Lemmas~\ref{lem:open} 
and~\ref{lem:integral}(a)). The two extensions over the boundary differ by a 
combination of $B_2,B_3,B_4$, which are linearly independent in $\Pic(\Mb)^{S_8}\otimes\Q$; 
comparing classes with Lemma~\ref{lem:classes}(b), $\lambda=\frac32H-\frac12B_3-B_4$, gives
\begin{equation}\label{eq:twist}
\pi^*\lambda^k(-2m\,\delta_1)\ \cong\ H_1^{\otimes d}\bigl(-(\tfrac k2+m)B_3-kB_4\bigr)
\end{equation}
where \eqref{eq:pullbacks} is used for the coefficient of $B_3$. 
So $H^0(\Hb,{\LL}^k(-2m\delta_1))$ consists of the elements of $(\mathcal{I}[D^{-1}])_d$ that are 
regular along $B_2$, vanish to order $\ge\frac k2+m$ along $B_3$ and to order $\ge k$ 
along $B_4$. By (a) the first condition means $J\in \mathcal{I}_d$, the second means $\vd(J)\ge2m$, 
and the third then holds by (b). The order of $J\in R_k$ along $\delta_1$ is $2\ord_{B_3}J-k=\vd(J)$.
\end{proof}

\begin{theorem}\label{prop:octic}
For every even $k$ and every even $\nu\ge0$ we have
\[
H^0\bigl(\Hb,{\LL}^{\otimes k}(-\nu\delta_1)\bigr)=\{J\in \mathcal{I}_{3k/2}:\ \vd(J)\ge\nu\}=R^{\ge\nu}_k .
\]
In particular $R_k=\{J\in \mathcal{I}_{3k/2}:\vd(J)\ge0\}$. 
Moreover $R^{\ge\nu+8}=\chi_{28}\,R^{\ge\nu}$ for every even $\nu\ge-2$, 
and $R^{\ge 2j}_k=D^j\cdot\{J\in \mathcal{I}_{3k/2-14j}:\ \vd(J)\ge -\tfrac{2j}{3}\}$ for $j\le3$.
\end{theorem}

\begin{proof}
The first statement is Proposition~\ref{prop:orders}(d). 
If $\vd(J)\ge\nu+8\ge6$, then $J=D^3J'$ by Proposition~\ref{prop:orders}(b), and 
$\vd(J')=\vd(J)-8\ge\nu$ since $\vd(D)=8/3$; the description of $R^{\ge2j}$ follows in the same way.
\end{proof}

\begin{remark} The proof shows why no condition along $\xi_0$ or $\xi_1$ appears there: 
regularity along $\xi_0$ is integrality of the invariant, 
and vanishing along $\xi_1$ is forced by vanishing along $\delta_1$.
The reason is that under the natural map $\Hb \to \mathcal{A}_3^*$ 
the divisors $\Xi_0$ and $\Xi_1$ 
are contracted to codimension $\geq 2$.
\end{remark}

\begin{corollary}\label{cor:modules}
For each even $k$, with the linearisations of 
Lemma~\ref{lem:integral}(c) we have
the identifications
$$
\begin{aligned}
R_k=H^0(\Mb,\mathcal L_{k,0})^{\mathfrak{S}_8}, \quad &
R^{\ge2}_k=H^0(\Mb,K\otimes\mathcal L_{k-8,0})^{\mathrm{sgn}}\, ,\\
R^{\ge4}_k=H^0(\Mb,\mathcal L_{k-14,0})^{\mathrm{sgn}}, \quad 
 & R^{\ge6}_k=H^0(\Mb,K\otimes\mathcal L_{k-22,0})^{\mathfrak{S}_8}\, ,\\
\end{aligned}
$$
where $(\cdot)^{\mathrm{sgn}}$ denotes the sign-isotypic part. Numerically the
corresponding classes  are 
$$
k\lambda, \quad  K+(k-8)\lambda, \quad  (k-14)\lambda\quad \text{ and} \quad K+(k-22)\lambda \, . 
$$
\end{corollary} 
\begin{proof}
This follows by 
Proposition~\ref{prop:orders}(c) and Lemma~\ref{lem:integral}(c). (For $m=2$ and $k<14$, and $m=3$ and $k<22$, both sides vanish.)
\end{proof}

We now define a graded module of $R$ that will be shown to be the canonical module.

\begin{definition}\label{def:omega}
Let $\omega=\bigoplus_k\omega_k$ with $\omega_k=R^{\ge-2}_{k-6}=\{J\in \mathcal{I}_{3(k-6)/2}:\vd(J)\ge-2\}$.
\end{definition}

\begin{corollary}\label{cor:omega} 
We can identify the module $\omega$ as follows:
$$
\omega_k=H^0(\Mb,K\otimes\mathcal L_{k,0})^{\mathfrak{S}_8}, \quad \text{and}
\quad R^{\ge6}_k=\chi_{28}\,\omega_{k-22}\, .
$$
\end{corollary}
\begin{proof}
By Corollary~\ref{cor:modules}, we have 
$H^0(\Mb,K\otimes\mathcal L_{k,0})^{\mathfrak{S}_8}=R^{\ge6}_{k+22}$, and by 
Theorem~\ref{prop:octic} with $\nu=-2$ this is $\chi_{28}R^{\ge-2}_{k-6}=\chi_{28}\,\omega_k$.
\end{proof}
\end{section}
\section{Cohen--Macaulayness and duality}\label{sec:CM}

With $R=\oplus_k H^0(\Hb,{\LL}^k)$ we set  $X=\Proj R$. 
Since the line bundle 
 ${\LL}$ is semi-ample and big, the morphism $f\colon\Mb\to X$ 
defined by the $\mathfrak{S}_8$-invariant sections of the powers of ${\LL}$ 
is generically finite of degree $8!$ onto its image, which is the image of $\Mt$,
 and contracts exactly the curves $C$ with $\lambda\cdot C=0$.

\begin{theorem}\label{thm:CM}
In characteristic $0$, the graded modules $R$, $R^{\ge2}$, $R^{\ge4}$, $R^{\ge6}$ 
over $R$ are Cohen--Macaulay of dimension $6$. Hence 
 all $R^{\ge 2m}$ \textup{($m\in\Z$)} 
are Cohen--Macaulay of dimension~$6$, and all $B(\nu)$ are Cohen--Macaulay of dimension $5$.
\end{theorem}

\begin{proof} We will apply the criterion of Grothendieck for depth via local cohomology, 
\cite[Thm.\ 3.5.7]{BH}.
Let $M$ be one of the four modules $R,R^{\ge2},R^{\ge4},R^{\ge6}$ 
of the theorem, and $\mathfrak m=R_+=\oplus_{k>0} R_k$. 
By Corollary~\ref{cor:modules}, $M=\bigoplus_{k\in\Z}H^0(\Mb,\mathcal L\otimes\mathcal L_{k,0})^{\chi}$, 
including negative $k$, with
\[
(\mathcal L,\chi)=(\mathcal O,1),\quad(K\otimes\mathcal L_{-8,0},\mathrm{sgn}),\quad(\mathcal L_{-14,0},\mathrm{sgn}),\quad(K\otimes\mathcal L_{-22,0},1)
\]
for $M=R,R^{\ge2},R^{\ge4},R^{\ge6}$ respectively; 
we write $\mathcal L+k\lambda$ for $\mathcal L\otimes\mathcal L_{k,0}$. 

The criterion says that $M$ is Cohen--Macaulay if $H^i_{\mathfrak{m}}(M)=(0)$ for all $i<\dim M$.
As each $M$ is a non-zero torsion-free module of rank $1$ over $R$ we need
vanishing for $i\leq 5$. 

Local cohomology of $M$ is computed as follows, see \cite[Appendix 4]{Eis}. 
Choose $N$ large and appropriate, as in Step~1 below, 
so that $\mathcal O_X(N)$ is an ample line bundle with $f^*\mathcal O_X(N)=\mathcal L_{N,0}$; 
replacing $N$ by a multiple we may assume that $R^{(N)}=\bigoplus_jH^0(X,\mathcal O_X(Nj))$ 
is generated in degree one \cite[III.1.3, Prop.~3]{BouAC}. 
In the following we use sometimes additive notation for ${\rm Pic}$ and write $\lambda$ for ${\LL}$.
As a module over the ring $R^{(N)}$, over which $R$ is finite, 
we have $M=\bigoplus_{0\le r<N}M_r$ with $M_r=\bigoplus_{j\in\Z}H^0(X,\mathcal{F}_r(Nj))$, 
with $\mathcal{F}_r=\bigl(f_*(\mathcal L+r\lambda)\bigr)^{\chi}$, a  coherent sheaf. 
Here $\mathfrak{S}_8$ acts on $f_*(\mathcal L+r\lambda)$ because $f$ is $\mathfrak{S}_8$-invariant 
and $\mathcal L+r\lambda$ is $\mathfrak{S}_8$-linearised, and $(\cdot)^\chi$ is the $\chi$-isotypic part.
Local cohomology with respect to $\mathfrak{m}$ equals that with respect to $\mathfrak{m}\cap R^{(N)}$, 
and for such section modules (sum over all $j\in\Z$) one has 
$H^0_{\mathfrak{m}}(M_r)=H^1_{\mathfrak{m}}(M_r)=0$ and 
$H^i_{\mathfrak{m}}(M_r)=\bigoplus_jH^{i-1}(X,\mathcal F_r(Nj))$ for $i\ge2$ 
\cite[(2.1.5)]{EGAIII}, \cite[Thm.~A4.1]{Eis}. 
By Step~1 and exactness of $\chi$-isotypic parts in characteristic $0$, we reduce to  
$\overline{M}_{0,8}$ 
and find $H^{i-1}(X,\mathcal F_r(Nj))=H^{i-1}(\Mb,\mathcal L+(r+Nj)\lambda)^{\chi}$. 
It therefore suffices to show the vanishing
\[
H^p(X,\widetilde M(k))=0\qquad (1\le p\le 4,\ k\in\Z)\, ,
\]
where $\widetilde{M}$ is the sheaf on $X$ defined by $M$. 
Note that we need also to treat the case of negative~$k$.

\emph{Step 1: reduction to $\Mb$.} We show $R^qf_*\mathcal O(\mathcal L+k\lambda)=0$ for $q>0$ 
and all $k$, using only the absolute vanishing of Steps~2 and~4 below, which are statements 
on $\Mb$ and do not use Step~1. Choose $N>0$ such that $\mathcal O_X(N)$ is invertible and 
$f^*\mathcal O_X(N)= \lambda^N$; this is possible because some power of $\lambda$ is generated 
by $\mathfrak{S}_8$-invariant sections (the norm $\prod_{\sigma} \sigma^*s$ with $\sigma \in \mathfrak{S}_8$  of a section 
not vanishing on the $\mathfrak{S}_8$-orbit of  a given point is invariant and does not vanish there). 
Fix $r\in\Z$ and $q>0$, and put $\mathcal F=R^qf_*\mathcal O(\mathcal L+r\lambda)$, 
a coherent sheaf on $X$. By the projection formula, 
$R^bf_*\mathcal O(\mathcal L+(r+Nj)\lambda)=R^bf_*\mathcal O(\mathcal L+r\lambda)\otimes\mathcal O_X(Nj)$ 
for all $b$. 
The Leray spectral sequence of $f$ for $\mathcal L+(r+Nj)\lambda$ is
\[
E_2^{a,b}=H^a\bigl(X,R^bf_*\mathcal O(\mathcal L+r\lambda)\otimes\mathcal O_X(Nj)\bigr)\ \Longrightarrow\ H^{a+b}\bigl(\Mb,\mathcal L+(r+Nj)\lambda\bigr),
\]
with $0\le b\le5$. For $j\gg0$ Serre vanishing on $X$, applied to the finitely many coherent sheaves $R^bf_*\mathcal O(\mathcal L+r\lambda)$, gives $E_2^{a,b}=0$ for all $a>0$; so the spectral sequence is concentrated in the column $a=0$, and
\[
H^q\bigl(\Mb,\mathcal L+(r+Nj)\lambda\bigr)=H^0\bigl(X,\mathcal F(Nj)\bigr)\qquad(j\gg0).
\]
For $j\gg0$ the left side vanishes: $\mathcal L+(r+Nj)\lambda$ is $j'\lambda$ with $j'\ge2$ (Step~2) 
or $K+j'\lambda$ with $j'>0$ (Step~4). Hence $\mathcal F(Nj)$ has no sections for all $j\gg0$, 
and since $\mathcal O_X(N)$ is ample, $\mathcal F=0$. 
Since $f$ is $\mathfrak{S}_8$-invariant, $\mathfrak{S}_8$ acts on the sheaves 
$R^bf_*\mathcal O(\mathcal L+k\lambda)$ 
and on the Leray spectral sequence, and taking $\chi$-isotypic parts is exact in characteristic $0$.
With $\widetilde M(k)=\bigl(f_*\mathcal O(\mathcal L+k\lambda)\bigr)^{\chi}$ and the vanishing of 
the higher direct images, the Leray spectral sequence gives 
$H^p(X,\widetilde M(k))=H^p(\Mb,\mathcal L+k\lambda)^{\chi}$. 
Note that for $\mathcal L=\mathcal O$ and $\chi=1$, we have  
$\widetilde M(0)=(f_*\mathcal O_{\Mb})^{\mathfrak{S}_8}=\mathcal O_X$, since $X=\Proj R$ and $R$ is normal.

\emph{Step 2:} We treat $j\lambda$ with $j>0$. 
Put $\Delta'=\tfrac58B_2+\tfrac18B_4$, a strict normal crossing 
 boundary with coefficients in $[0,1)$. 
By Lemma~\ref{lem:classes}, we have 
\begin{equation}\label{eq:KB}
2\lambda-K-\Delta'=\tfrac18(K+B),\qquad B=B_2+B_3+B_4 ,
\end{equation}
as one checks coefficientwise: 
$\bigl(\tfrac37+\tfrac27-\tfrac58,\ \tfrac27-\tfrac17,\ \tfrac47-\tfrac27-\tfrac18\bigr)=\bigl(\tfrac5{56},\tfrac8{56},\tfrac9{56}\bigr)$ 
and $K+B=\tfrac17(5B_2+8B_3+9B_4)$. Thus $j\lambda-K-\Delta'=(j-2)\lambda+\tfrac18(K+B)$ 
is ample for $j\ge2$ (as $\lambda$ is nef and $K+B$ ample as observed above), 
and Kawamata--Viehweg \cite{Kaw,Vi} gives $H^p(\Mb,j\lambda)=0$ for $p>0$. 
All $j$ occurring are even, so $j\ge2$.

\emph{Step 3:}  We show $H^p(\Mb,j\lambda)=0$ for $j\leq 0$. 
For $j=0$, the group $H^p(\Mb,\mathcal O)$ vanishes for $p>0$ since $\Mb$ is a smooth rational variety. 
For $j<0$, Serre duality gives $H^p(j\lambda)\cong H^{5-p}(K+|j|\lambda)^\vee$, 
which vanishes for $5-p>0$ by Kawamata--Viehweg, as $\lambda$ is nef and big.

\emph{Step 4: $K+j\lambda$.} For $j>0$ we have vanishing by Kawamata--Viehweg. 
For $j=0$, $H^p(K)\cong H^{5-p}(\mathcal O)^\vee=0$ for $p\le4$. 
For $j<0$, $H^p(K-|j|\lambda)\cong H^{5-p}(|j|\lambda)^\vee=0$ by Step 2 for $p\le 4$.

\emph{The other modules.} Theorem~\ref{prop:octic} allows us to use
$R^{\ge 2m+8}=\chi_{28}R^{\ge 2m}\cong R^{\ge2m}(-28)$, 
so every $R^{\ge2m}$ is isomorphic to a shift of one of the four. 
Finally, the long exact sequence of local cohomology of 
$0\to R^{\ge\nu+2}\to R^{\ge\nu}\to B(\nu)\to0$, 
with $H^i_{\mathfrak{m}}(R^{\ge\nu})=H^i_{\mathfrak{m}}(R^{\ge\nu+2})=0$ for $i<6$, 
gives $H^i_{\mathfrak{m}}(B(\nu))=0$ for $i<5$. 
Since $\chi_{28}B(\nu)\subset R^{\ge\nu+8}/R^{\ge\nu+2}=0$ and $\chi_{28}$ 
is a non-zero-divisor on $R$, we see that $\dim B(\nu)\le5$; as $B(\nu)\ne0$ has depth $\ge5$, 
it is Cohen--Macaulay of dimension~$5$.
\end{proof}

\begin{remark}\label{only-inputs}
The only inputs are: $\lambda$ is nef and big, $K+B$ with $B=B_2+B_3+B_4$ is ample by \cite[Lemma~3.6]{KM},
the identity $2\lambda-K-\Delta'=\tfrac18(K+B)$ , and Kawamata--Viehweg vanishing on the smooth variety $\Mb$.
In particular no information on the cone of curves of $\Mb$ (F-conjecture) is needed. 
Since Step~1 uses only absolute vanishing for large weights, the proof works verbatim over any field 
where Kawamata--Viehweg vanishing holds for $(\Mb,\Delta')$ and taking $\mathfrak{S}_8$-invariants is exact; 
for instance in characteristic $p\ge11$, by Deligne--Illusie \cite{DI}, since $(\Mb,B)$ is an snc pair 
smooth over $\Z$ of dimension $5<p$, so this applies, \cite[\S11]{EV}.
\end{remark}

\begin{remark}[Canonical class]\label{rem:canonical}
The canonical module can be read off from the canonical class of $\Hb$.
We know that  $p: \bar{\mathcal{H}}_3 \to \widetilde{M}_{0,8}$
is ramified only along $B_2$ and $q: \overline{M}_{0,8}\to \widetilde{M}_{0,8}$
 only along $\Delta_1$ (the elliptic-tail involution),
so $K_{\Mb}=p^*K_{\Mt}+B_2$ and $K_{\Hb}=q^*K_{\Mt}+\delta_1$.
With Lemma~\ref{lem:classes}(c) we find
 $\pi^*K_{\Hb}=\lambda-\tfrac32B_2+\tfrac12B_3=\tfrac1{14}(-18B_2+9B_3+4B_4)$, that is,
\[
K_{\Hb}=-6\lambda+3\delta_1+2\xi_1,\qquad K_{\Mt}=-6\lambda+\bar B_3+2\bar B_4\quad\text{in }\Pic\otimes\Q .
\]
Thus $\bigoplus_kH^0(\Hb,K_{\Hb}\otimes {\LL}^{k})$ consists of forms of
weight $k-6$ with poles of order at most $3$ along $\delta_1$ and 
at most order $2$ along $\xi_1$.
Since the valuation 
$\vd$ takes even values, the first condition is $\vd\ge-2$; and for $\vd\ge-2$
the order along $\xi_1$ is automatically $\ge-2$ (Proposition~\ref{prop:orders}(b) with $m=-1$).
So this module is $R^{\ge-2}(-6)=\omega$, in accordance with Corollary~\ref{cor:duality}(a):
the $a$-invariant $-6$ is the coefficient of $\lambda$ in $K_{\Hb}$, and the double pole
along $\delta_1$ in $\omega$ is the $\delta_1$-part of $K_{\Hb}$ rounded down to an even order.
\end{remark}

\begin{corollary}\label{cor:duality}
\begin{enumerate}[label=(\alph*)]
\item The module $\omega$ is the graded canonical module of $R$.
\item The Hilbert series satisfy $H_\omega(t)=H_R(1/t)$ and $a(R)=-6$.
\item We have $t^{-22}H_{R^{\ge2}}(t)=H_{R^{\ge4}}(1/t)$.
\item For all even $\nu$, with $B_\nu(t)=\sum_k\dim B(\nu)_kt^k$ and $B_{\nu+8}(t)=t^{28}B_\nu(t)$,
one has
\[
B_\nu(t)=-t^{22}B_{4-\nu}(1/t).
\]
\end{enumerate}
\end{corollary}

\begin{proof}
Let $(\mathcal L,\chi)$ be one of the pairs of Corollary~\ref{cor:modules} 
and $M_k=H^0(\Mb,\mathcal L+k\lambda)^{\chi}$.
We use the notation of the proof of Theorem~\ref{thm:CM}.
 
\emph{Vanishing.} By Steps~2--4 of the proof of Theorem~\ref{thm:CM},
we have the vanishing  $H^p(\Mb,\mathcal L+k\lambda)=0$ for $1\le p\le4$ and all even $k$.
So only $H^0$ and $H^5$ play a role.

\emph{Euler characteristic.} Put $P(k)=\sum_p(-1)^p\dim H^p(\Mb,\mathcal L+k\lambda)^{\chi}$. 
By Step~1, $H^p(\Mb,\mathcal L+k\lambda)^{\chi}=H^p(X,\mathcal F_r(Nj))$ for $k=r+Nj$, 
with $\mathcal F_r$ coherent and $\mathcal O_X(N)$ ample. 
For a coherent sheaf $\mathcal F$ on a projective variety and a line bundle $\mathcal M$, 
the function $j\mapsto\chi(\mathcal F\otimes\mathcal M^{j})$ is a polynomial in 
$j$ \cite{Sn}, \cite[Ex.~III.5.2]{Ha77}. 
Hence for each residue $r$ mod $N$ the function $j\mapsto P(r+Nj)$ is a polynomial, 
i.e.\ $P$ is a quasi-polynomial of period $N$. Note that $f$ is a quasi-polynomial
if and only if $\sum_k f(k)t^k$ is a rational function whose denominator has only roots 
of unity as zeroes by \cite[Vol.\ I, \S 4.4]{St2}. For a quasi-polynomial $f$ we have
that $f_{+}=\sum_{k\geq 0} f(k)t^k$ and $f_{-}=-\sum_{k< 0}f(k)t^k$ are expansions of
rational functions  and $f_{+}-f_{-}=0$. 
We get  $\sum_{k\in\Z}P(k)t^k=0$ as a rational function.

\emph{Duality.} Equivariant Serre duality with $K$ canonically linearised gives 
$H^5(\Mb,\mathcal L+k\lambda)^{\chi}\cong H^0(\Mb,K-\mathcal L-k\lambda)^{\chi,\vee}$, and up to a shift by a multiple of $\lambda$, $K-\mathcal L$ is again one of the four bundles. Explicitly: $\mathcal O\leftrightarrow K\otimes\mathcal L_{-22,0}$ (trivial character) 
and $\mathcal L_{-14,0}\leftrightarrow K\otimes\mathcal L_{-8,0}$ (character $\mathrm{sgn}$, since $K\otimes(K\otimes\mathcal L_{-8,0})^{-1}=\mathcal L_{8,0}$). For $\mathcal L\in\{\mathcal O,\mathcal L_{-14,0}\}$ and each $k$, at most one of $H^0$ and $H^5$ is non-zero: $H^0(j\lambda)=0$ for $j<0$, while $H^5(j\lambda)=0$ for $j\ge0$ (Steps~2 and~3).

\emph{Conclusion.} For $\mathcal L=\mathcal O$, $\chi=1$ we get 
$P(k)=\dim R_k-\dim H^0(K-k\lambda)^{\mathfrak{S}_8}=\dim R_k-\dim\omega_{-k}$, 
using Corollary~\ref{cor:omega} or, more geometrically, 
Remark~\ref{rem:canonical}: $H^0(\Hb,K_{\Hb}\otimes\lambda^{k})=\omega_k$ with 
$K_{\Hb}=-6\lambda+3\delta_1+2\xi_1$. Hence $H_R(t)=H_\omega(1/t)$, which is 
(b) at the level of Hilbert series. In the same way, $(\mathcal L_{-14,0},\mathrm{sgn})$ 
gives $P(k)=\dim R^{\ge4}_k-\dim R^{\ge2}_{22-k}$, hence $H_{R^{\ge4}}(t)=t^{22}H_{R^{\ge2}}(1/t)$, 
which is (c). Since $R^{\ge6}_k=\chi_{28}\,\omega_{k-22}$ (Corollary~\ref{cor:omega}), 
we have $H_{R^{\ge6}}(t)=t^{22}H_\omega(t)$, and the first identity gives $H_{R^{\ge6}}(t)=t^{22}H_R(1/t)$. 
Then (d) follows as before from $R^{\ge\nu+8}=\chi_{28}R^{\ge\nu}$. 
\end{proof}
\begin{remark}
The module statement of Corollary~\ref{cor:duality}(a), that $\omega$ is isomorphic, 
as a graded $R$-module, to the graded canonical module 
$\omega_R=\operatorname{Hom}(H^6_{\mathfrak m}(R),\C)$, 
uses the description $H^6_{\mathfrak m}(R)_{-k}=H^5(\Mb,\mathcal L_{-k,0})^{\mathfrak{S}_8}$ 
from the proof of Theorem~\ref{thm:CM}; and the duality theory of 
$\omega_R$ (that $\omega_R$ is a dualizing module, and Stanley's $H_{\omega_R}(t)=H_R(1/t)$) 
requires $R$ to be Cohen--Macaulay. This implies that 
its graded canonical module is the graded Matlis dual of 
$H^6_{\mathfrak m}(R)$: $(\omega_R)_k=\bigl(H^6_{\mathfrak m}(R)_{-k}\bigr)^\vee$, see \cite[\S 3.2]{BH}. 
By the description of local cohomology in the proof of 
Theorem~\ref{thm:CM}, $H^6_{\mathfrak m}(R)_{-k}=H^5(\Mb,\mathcal L_{-k,0})^{\mathfrak{S}_8}$, 
and equivariant Serre duality on $\Mb$ (with $K$ canonically linearised) identifies its dual with 
$H^0(\Mb,K\otimes\mathcal L_{k,0})^{\mathfrak{S}_8}$, compatibly with multiplication by $R$.
\end{remark}

\begin{section}{Intermezzo: recall of modular forms of genus $1$ and $2$}\label{sec:intermezzo}
In genus one the ring $R(\Gamma_1)$ is generated by Eisenstein series $E_4$ and $E_6$, while the ideal of
cusp forms is generated by $\Delta=(E_4^3-E_6^2)/1728$ of weight $12$. For genus $2$ we write $M_{j,k}(\Gamma_2)$
for $H^0(\mathcal{A}_2, {\rm Sym}^j({\EE})\otimes \det({\EE})^k)$. Here we shall use the description of
$\mathcal{M}_2$ as a stack quotient $[V_{6,-2}^0/{\rm GL}(V)]$ with 
$V$ the 2-dimensional complex vector space generated by $x$ and $y$ and
 $V_{6,-2}={\rm Sym}^6(V)\otimes \det(V)^{-2}$ 
the space of binary sextics with the action of ${\rm GL}(V)$ by 
$$
f(x,y) \mapsto (ad-bc)^{-2}(f(ax+by,cx+dy)\, ,
$$
and $V_{6,-2}^0$ the open set where the discriminant is non-zero.
The Hodge bundle then corresponds to the equivariant bundle $V$ on $V_{6,-2}^0$.

We use invariant theory for the space ${\rm Sym}^6(V)$ of binary sextics 
and we write a general element of this space as
\begin{equation}\label{GeneralBinarySextic}
f=a_0x^6+a_1x^5y+a_2x^4y^2+a_3x^3y^3+a_4x^2y^4+a_5xy^5+a_6y^6.
\end{equation}
If ${\rm Sym}^m(V)$ denotes the space of binary quantics of degree $m$ then we define the 
$k$th transvectant as follows. It
is a map ${\rm Sym}^m(V) \times  {\rm Sym}^n(V) \to {\rm Sym}^{m+n-2k}(V)$ 
that sends a pair $(g,h)$ to
\begin{equation}\label{eq:transvectant}
\big(g,h\big)_k
=\frac{(m-k)!(n-k)!}{m!n!}
\sum_{j=0}^{k}
(-1)^{j} \binom{k}{j}
\frac{\partial^k g}{\partial x_1^{k-j}\partial x_2^j}\,
\frac{\partial^k h}{\partial x_1^{j}\partial x_2^{k-j}}.
\end{equation}
By setting $C_{2,4}=75\,\big(f,f\big)_4$ and $C_{3,2}=30\,\big(f,C_{2,4}\big)_4$, 
we know that the graded ring of invariants of even degree of binary sextics, $\mathcal{J}_6^{\text{ev}}$, 
is generated by invariants of degree $2$, $4$, $6$ and $10$ that we choose as follows:
\[
C_{2}=60\,\big(f,f\big)_6, \quad 
C_{4}=2\,\big(C_{2,4},C_{2,4}\big)_4, \quad
C_{6}=2\,\big(C_{3,2},C_{3,2}\big)_2, \quad
C_{10}=20\,\big(f,C_{3,2}^3\big)_6.
\]
We normalised these generators such that they have coprime integral coefficients. For example we have
\[
C_{2}=120a_0a_6 - 20a_1a_5 + 8a_2a_4 - 3a_3^2.
\]
The discriminant, $D_6$, of $f$ is given by
\[
D_6=-(96C_2^5-305C_2^3C_4-35C_2^2C_6 +240C_2C_4^2 + 48C_4C_6 + 12C_{10})/\left(2\right)^{7} \left(3\right) \left(5\right)^{5}.
\]
Recall that we have the following map:
\[
c \colon
\mathcal{J}_6^{\text{ev}}  \to  \widetilde{M}(\Gamma_2), \qquad
C=C(a_0,\ldots,a_6) \mapsto  F=C(\alpha_0,\ldots,\alpha_6)
\]
where  $\widetilde{M}(\Gamma_2)=R(\Gamma_2)[1/\chi_{10}]$ 
denotes the space of meromorphic Siegel modular form 
of degree two with possible poles only along 
$\mathcal{A}_{1,1}$ and $(\alpha_0,\ldots,\alpha_6)$ 
are the components of the vector-valued meromorphic Siegel modular form
\[
\chi_{6,-2}=\chi_{3,6}/\chi_5=\left(\alpha_0,\ldots,\alpha_6\right)^t\, ,
\]
where $\chi_5$ and $\chi_{6,3}$ are expressed in theta series (\cite{CvdGG})
$$
 \chi_5=-\big(\prod_{i=1}^{10} \vartheta_i\big)/64 \quad \text{and} \quad 
\chi_{6,3}={\rm Sym}^6(G_1,\ldots,G_6)/64 \pi^6.
$$
Here $\vartheta_i$ for $1 \leqslant i \leqslant 10$ denotes the even theta constants of degree while $G_i$ for  $1 \leqslant i \leqslant 6$ denotes the gradient of the odd ones. The Fourier expansion of $\chi_{6,-2}$ starts with
\[
\chi_{6,-2}(\tau)=
\left(
\begin{smallmatrix}  
-4(u^{-1}-2+u)q_1+\ldots \\ 
12(u^{-1}-u)q_1+\ldots \\ 
1-12(u^{-1}+u)q_1+\ldots \\ 
2\big(\frac{u+1}{u-1}\big)+4(u^{-1}-u)(q_1+q_2)+\ldots \\  
1-12(u^{-1}+u)q_2+\ldots\\ 
12(u^{-1}-u)q_2+\ldots \\ 
-4(u^{-1}-2+u)q_2+\ldots 
\end{smallmatrix}
\right)
\quad
\text{where} \quad q_1=e^{2 \pi i \tau_1}, q_2=e^{2 \pi i \tau_2} \text{ and } u=e^{2 \pi i \tau_{12}} 
\]
for any  $\tau=\left(\begin{smallmatrix}\tau_1 & \tau_{12} \\ \tau_{12} & \tau_2\end{smallmatrix}\right)\in \mathfrak{H}_2$.
By applying \cite[Theorem 1]{CFvdG}, we find that the following invariants provide Siegel modular forms of degree $2$ and weight $4$, $6$, $10$ and $12$:
\[
\psi_4= c(3C_4-C_2^2)/20, \quad \psi_6=c(28C_2^3-57C_2C_4-3C_6)/800, \quad
\chi_{10}=c(D_6)/\left(2\right)^{12}, \quad  \chi_{12}=-c(C_2D_6)/2^{14}.
\]
The Fourier expansions of $\psi_4$, $\psi_6$, $\chi_{10}$ and $\chi_{12}$ start with
\begin{align*}
\psi_4(\tau)&=1+240q_1+240q_2\ldots\\
\psi_6(\tau)&=1-504q_1-504q_2\ldots\\
\chi_{10}(\tau)&=(u^{-1}-2+u)q_1q_2+\ldots\\
\chi_{12}(\tau)&=(u^{-1}+10+u)q_1q_2+\ldots
\end{align*}
Here $\psi_4$ and $\psi_6$ are Eisensein series
and $\chi_{10}$ and $\chi_{12}$ are cusp forms.
The subring $R^{\rm ev}(\Gamma_2)$ of modular forms of even weight is a polynomial ring generated by
$\psi_4,\psi_6,\chi_{10},\chi_{12}$ as Igusa proved \cite{Igusa1960,Igusa1967}. 

Thus modular forms on $\mathcal{A}_2$  can be described as elements of the ring of covariants of
binary sextics that satisfy an order condition along the locus $\mathcal{A}_{1,1}$ of products of elliptic
curves by \cite{CFvdG}. The paper \cite{CvdG2026} also deals with Siegel
modular forms of level $2$.
Here we use that Torelli identifies $\mathcal{M}_2$ with $\mathcal{A}_2-\mathcal{A}_{1,1}$
and $\overline{\mathcal{M}}_2$ defines a compactification $\widetilde{\mathcal{A}}_2$ of $\mathcal{A}_2$.
More precisely, a form in $M_{j,k}(\Gamma_2)$ is a covariant of  degree $k+j/2$ 
(its degree in $a_0,\ldots,a_6$) and order $j$ (the degree in $x,y$), 
subject to a holomorphy condition along the locus $\A_{1,1}$ 
of products of elliptic curves \cite[Criterion~7.4]{CvdG2026}. 
Igusa's cusp form 
$\chi_5$ has the nontrivial character $\varepsilon$ of $\Gamma_2$, $\chi_5^2=\chi_{10}$, 
and $\chi_5$ vanishes to order one exactly along $\A_{1,1}$.

This extends to the case of genus $2$ and level $2$. Modular forms on the moduli space
$\mathcal{A}_2[2]$
of principally polarized abelian surfaces with a level $2$ structure and on the 
space curves of compact type of genus $2$ with a Weierstrass point $\mathcal{M}_2^{\mathrm ct}[w]=
\mathcal{A}_2[w]$ can be described by invariant theory. We sometimes write 
$R(\Gamma_2[w])$ for $R(\mathcal{A}_2[w])$. We refer to \cite{CvdG2026}.
\end{section}
\begin{section}{A homogeneous system of parameters}\label{sec:hsop}
In this section we will construct a homogeneous system of parameters, that is, a minimal set $\{r_1,\ldots,r_n\}$
of elements of $R$ such that  $R/(r_1,\ldots,r_n)$ is of finite length.

\subsection{Restriction to $\delta_1$}\label{ss:restriction}
The divisor $\Delta_1$ is the image of 
$\overline{\mathcal M}_{2}[w]\times\overline{\mathcal{M}}_{1,1}$, with
$\overline{\mathcal M}_{2}[w]$ the moduli spaces of curves of genus $2$ with a marked Weierstrass point  
that  can be identified with $\widetilde{\mathcal{A}}_2[w]$.
The class $\lambda$ pulls back to $\lambda_2\boxtimes\lambda_1$. 
For $J\in R^{\ge\nu}_k$
we consider the leading term along $\Delta_1$.  
The conormal bundle of $\Delta_1$, pulled back to 
$\overline{\mathcal A}_{2}[w]\times\overline{\mathcal{M}}_{1,1}$, is $\psi_w\boxtimes\psi_0$, 
and $\psi_0=\lambda_1$ on $\overline{\mathcal{M}}_{1,1}$.
So the leading term is a section
\[
\lead_\nu(J)\in H^0\bigl(\overline{\mathcal A}_{2}[w]\times\overline{\mathcal{M}}_{1,1},\ (\lambda_2^k\otimes\psi_w^\nu)\boxtimes\lambda_1^{k+\nu}\bigr)=H^0(\overline{\mathcal A}_{2}[w],\lambda_2^k\otimes\psi_w^\nu)\otimes M_{k+\nu}(\Gamma_1),
\]
To calculate it we take the family \eqref{eq:family} with
$f_s(x,y)=g(x,y)\,\bigl(x^3+s^2u\,xy^2+s^3v\,y^3\bigr)$
the genus~$2$ component is $y^2=x\,g(x)$, 
with the marked Weierstrass point at $x=0$, and the elliptic component is $y^2=x^3+ux+v$. 
Then we set
\[
\lead_\nu(J)=\text{the coefficient of $s^{(k+\nu)/2}$ in $J(f_s)$.}
\]
This is a function of $(g,u,v)$. 
Write $J$ as a polynomial in the coefficients $a_0,\dots,a_8$ of $f=\sum_ia_ix^{8-i}y^i$, and $g=\sum_{j=0}^5b_jx^{5-j}y^j$, so that $g(0)=b_5$ and $h=x\,g=\sum_jb_jx^{6-j}y^j$. Then $f_s$ has coefficients
\[
a_i=b_i+u\,s^2\,b_{i-2}+v\,s^3\,b_{i-3}\qquad(b_j=0\text{ for }j\notin[0,5]),
\]
and $\lead_\nu(J)$ is the coefficient of
$s^{(k+\nu)/2}$ in 
$J\bigl(b_i+us^2b_{i-2}+vs^3b_{i-3}\bigr)$
and this equals
$$
b_5^{(k-\nu)/2}\sum_{4a+6c=k+\nu}P_{ac}(b_0,\dots,b_5)\,u^av^c\, .
$$
For $\nu=0$ this is the restriction of $J$ to $\delta_1$; it gives an injection
\begin{equation}\label{eq:B0}
B(0)_k\hookrightarrow H^0(\overline{\mathcal M}_{2}[w],{\LL}^k)\otimes M_k(\Gamma_1)\, .
\end{equation}

\begin{definition}[Sign]\label{def:sign}
Let $P_0$ be the point of $\delta_1$ given by $g=(x+3)(x+2)(x+1)(x-1)(x-2)$ 
and $(u,v)=(-7,6)$; there $\psi_4,\psi_6,\chi_{10},\chi_{12},E_4=-3u,
E_6=(27/2)v,\Delta=-2^{-8}(4u^3+27v^2)$ 
are all positive. A non-zero form $J\in R$ is \emph{positive} if the first 
non-zero coefficient of $J(f_s)$ in $s$, at $P_0$, is positive; equivalently, 
its leading term along $\delta_1$ is positive at $P_0$. All generators below are positive.
\end{definition}

\subsection{Six octic invariants}
\begin{definition}\label{def:a}
In terms of the roots of $f=\prod_{i=1}^8(x-r_iy)$ (extended to all octics by homogeneity), 
with $(ij)=r_i-r_j$, $(abcd,efgh)$ the product of the differences within each block, 
$D^{1/2}=\prod_{i<j}(ij)$, $\Pi_{78}=\prod_{i\le6}(i7)(i8)$ and $\Sigma$ the sum over the distinct 
$\mathfrak{S}_8$-images, let
\begin{gather*}
a_4=\tfrac18\,\Sigma\,(1234,5678)^2,\qquad a_6=[I_9],\qquad a_{12}=I_4\,D=\tfrac1{21}(J_4-16J_2^2)\,D,\\
a'_{12}=\tfrac12\Bigl(\Sigma\,(12)^2(36)^2(45)^2\,\Pi_{78}\,\frac{D}{(78)^2}+6\,\Sigma\,\frac{D^{3/2}}{(1234,5678)}\Bigr),\qquad
a_{20}=\Sigma\,\Pi_{78}\frac{D^2}{(78)^4},\\
a_{30}=\Sigma\,(18)(27)(38)(47)(58)(67)\,\Pi_{78}\,\frac{D^3}{(78)^6}.
\end{gather*}
\end{definition}

\begin{remark}
All six are primitive and positive (Definitions~\ref{def:primitive}, \ref{def:sign}); $a_4=[I_6]$, $a_{12}=[I_4D]$, 
and $a'_{12},a_{20},a_{30}$ are the primitive forms of the invariants $P_{\alpha'_{12}},P_{\alpha_{20}},
P_{\alpha_{30}}$ 
of the ancillary file \url{https://arxiv.org/src/<id>/anc/generators.mpl}, which have $68$, $482$ and $2660$ terms in $J_2,\dots,J_{10}$. 

The root formulas are those of Tsuyumine \cite[Ch.~V]{Tsuyumine} for the restrictions of his Siegel modular forms 
$\alpha_4,\alpha'_{12},\alpha_{20},\alpha_{30}$ (with some misprints corrected), 
here with the constants that make them primitive; they are simply definitions of 
octic invariants, and that they are restrictions of Siegel modular forms is 
proved independently in Proposition~\ref{prop:quarticlifts}. Each of the six has valuation $0$ 
(by Lemma~\ref{lem:exactmu}), so they lie in $R$ by Theorem~\ref{prop:octic}.
\end{remark}

\begin{proposition}\label{prop:restrictions}
The restrictions of the six invariants to $\delta_1$, in the sense of \eqref{eq:B0}, 
are invariant under permutations of the six roots of $h=x\,g$; that is, they do not depend 
on the marked Weierstrass point. In terms of the normalised generators for genus $1$ and $2$ 
they are:
\begin{center}
\begin{tabular}{ll}
\toprule
invariant & restriction to $\delta_1$\\
\midrule
$a_4$ & $\psi_4\otimes E_4$\\
$a_6$ & $8\,\psi_6\otimes E_6$\\
$a_{12}$ & $3\cdot2^{22}\,\chi_{12}\otimes\Delta$\\
$a'_{12}$ & $\frac{2^{14}}3\,\chi_{12}\otimes(2E_4^3+E_6^2)+\frac{2^{10}}9\,(\psi_4^3-\psi_6^2)\otimes\Delta$\\
$a_{20}$ & $\frac{2^{24}}{27}\,\chi_{10}^2\otimes E_4^2(7E_4^3+20E_6^2)$\\
$a_{30}$ & $\frac{5\cdot2^{38}}{3^6}\,\chi_{10}^3\otimes E_6(313E_4^6+400E_4^3E_6^2+16E_6^4)$\\
\bottomrule
\end{tabular}
\end{center}
\end{proposition}

\begin{corollary}\label{cor:eisenstein}
The restrictions to $\Hb$ of the Siegel Eisenstein series of degree $3$ 
and weights $4$, $6$ are $a_4$ and $\frac18a_6$. In particular 
$a_4=\frac18\Sigma(1234,5678)^2$ is the image of $\frac18\sum_m\theta_m^8$ 
under Thomae's formula, with constant $1$ in our normalisation.
\end{corollary}
\begin{remark}
By contrast the form $r_{12}=I_2^2D\in R_{12}$ has a restriction to $\delta_1$
that depends on the marked Weierstrass point; it is not the restriction of a
Siegel modular form.
\end{remark}

\begin{theorem}\label{thm:hsop}
The sequence $\theta=(\theta_1,\ldots, \theta_6)$ given by 
\[
\theta=\bigl(a_{12},\ a'_{12},\ a_4^3+a_6^2,\ a_{20}+a_4^5,\ a_{30}+a_6^5,\ \chi_{28}\bigr)
\]
is a homogeneous system of parameters of $R$. 
The same holds with any signs $\pm$ in the elements $\theta_3,\theta_4,\theta_5$.
\end{theorem}

\begin{proof}
Since $\dim R=6$ it suffices to show that $R/(\theta)$ has finite length.
As a first step we reduce this to an assertion about $B(0)$.
The quotient $R/\chi_{28}R=R/R^{\ge8}$ has a finite filtration with 
quotients $B(0),B(2),B(4),B(6)$. Each $B(\nu)$ is a finitely generated $B(0)$-module, 
since $R\cdot R^{\ge\nu}\subset R^{\ge\nu}$ and $R^{\ge2}R^{\ge\nu}\subset R^{\ge\nu+2}$. 
By the graded Nakayama lemma it suffices that $B(0)$ is a finite module over 
$\C[\bar\theta_1,\dots,\bar\theta_5]$, where $\bar\theta_i$ 
is the image of $\theta_i$ under the map $R\to R/R^{\geq 2}$.

As a second step we  now reduce this to zeros on a product of weighted projective spaces.
The ring $R(\Gamma_2[w])$ of modular forms on $\mathcal{A}_2[w]$ (see Section \ref{sec:intermezzo}), 
which is  also the invariants under $\mathfrak{S}_5$ 
of the ring of modular forms of level $2$, is integral over $R(\Gamma_2)$
and a finite $R(\Gamma_2)$-module.
By \eqref{eq:B0}, $B(0)$ is a submodule of the diagonal ring $\oplus_k M_k(\Gamma_2[w])\otimes M_k(\Gamma_1)$
and this ring is finite over $S=\oplus_k M_k(\Gamma_2)\otimes M_k(\Gamma_1)$. So $B(0)$ is a finite $S$-module.
By Proposition~\ref{prop:restrictions},  we have $\bar\theta_1,\dots,\bar\theta_5\in S$.
Now $S$ is the ring of invariants of the torus $\mathbb G_m$ acting on
$\C[\psi_4,\psi_6,\chi_{10},\chi_{12},E_4,E_6]$ with weight equal to the degree 
on the first four variables and minus the degree on $E_4,E_6$.
A point of $\operatorname{Spec}S$ other than the vertex is the image of a closed orbit
$\mathbb G_m\cdot(x,y)$ with $x=(\psi_4,\dots,\chi_{12})\ne0$ and $y=(E_4,E_6)\ne0$
(if $x=0$ or $y=0$ the orbit closure contains $0$). So, by the graded Nullstellensatz,
it suffices that $\bar\theta_1,\dots,\bar\theta_5$ have no common zero $(x,y)$ with
$x\ne0$, $y\ne0$, i.e.\ on the product of weighted projective spaces $\PP(4,6,10,12)\times\PP(4,6)$.

Now we show that there a no common zeros in $\PP(4,6,10,12)\times\PP(4,6)$.
By Proposition~\ref{prop:restrictions}, with $Q=313E_4^6+400E_4^3E_6^2+16E_6^4$ and up 
to positive constants in $\bar\theta_1$,
\begin{gather*}
\bar\theta_1=\chi_{12}\Delta,\qquad \bar\theta_2=\tfrac{2^{14}}3\chi_{12}(2E_4^3+E_6^2)+\tfrac{2^{10}}9(\psi_4^3-\psi_6^2)\Delta,\qquad \bar\theta_3=\psi_4^3E_4^3+64\,\psi_6^2E_6^2,\\
\bar\theta_4=\tfrac{2^{24}}{27}\chi_{10}^2E_4^2(7E_4^3+20E_6^2)+\psi_4^5E_4^5,\qquad \bar\theta_5=\tfrac{5\cdot2^{38}}{3^6}\chi_{10}^3E_6\,Q+2^{15}\psi_6^5E_6^5,
\end{gather*}
where $1728\Delta=E_4^3-E_6^2$. Suppose all five vanish at a point 
with $(\psi_4,\psi_6,\chi_{10},\chi_{12})\ne0$ and $(E_4,E_6)\ne0$. 
We use the two torus actions to normalise coordinates.
\begin{enumerate}[label=(\roman*)]
\item $\chi_{12}=0$. Otherwise $\Delta=0$ and $2E_4^3+E_6^2=0$, so $E_4^3=E_6^2=0$. Hence $\bar\theta_2=\frac{2^{10}}9(\psi_4^3-\psi_6^2)\Delta=0$.
\item Case $\Delta=0$. Then $E_4^3=E_6^2\ne0$ and we may take $E_4=E_6=1$, so $Q=3^6$. Now $\bar\theta_3=0$ gives $\psi_6^2=-\frac1{64}\psi_4^3$ and $\bar\theta_4=0$ gives $2^{24}\chi_{10}^2=-\psi_4^5$; so $\psi_4\ne0$ (else every coordinate vanishes), and we take $\psi_4=1$. Then $\bar\theta_5=0$ reads $5\cdot2^{23}\chi_{10}^3=-\psi_6^5$, and squaring gives $25\cdot2^{46}(-2^{-24})^3=(-2^{-6})^5$, i.e.\ $-25\cdot2^{-26}=-2^{-30}$, which is false.
\item Case $\Delta\ne0$, so $\psi_4^3=\psi_6^2$, and $\psi_4=0$. Then $\psi_6=0$, so $\chi_{10}\ne0$, and $\bar\theta_4=\bar\theta_5=0$ give $E_4^2(7E_4^3+20E_6^2)=0$ and $E_6Q=0$. If $E_4=0$ then $Q=16E_6^4$ forces $E_6=0$; if $E_4\ne0$ then $E_4^3=-\frac{20}7E_6^2$, so $E_6\ne0$ and $Q=\frac{69984}{49}E_6^4\ne0$. Both are impossible.
\item Case $\Delta\ne0$ and $\psi_4^3=\psi_6^2\ne0$; take $\psi_4=\psi_6=1$. Then $\bar\theta_3=0$ gives $E_4^3=-64E_6^2$, so $E_4,E_6\ne0$, and we take $E_6=1$, $E_4=-4$; then $Q=1256464$. Now $\bar\theta_4=0$ gives $\chi_{10}^2=-\frac{27}{2^{20}\cdot107}<0$, while $\bar\theta_5=0$ gives $\chi_{10}^3=-\frac{3^6}{5\cdot2^{23}Q}\in\mathbb R$, so $\chi_{10}^6>0$; but $\chi_{10}^6=(\chi_{10}^2)^3<0$, a contradiction.
\end{enumerate}
For the other sign choices $\theta_3=a_4^3\pm a_6^2$, $\theta_4=a_{20}\pm a_4^5$, $\theta_5=a_{30}\pm a_6^5$ the same steps apply. Case (i) and case (iii) do not involve the signs. In case (ii), $\bar\theta_3=\bar\theta_4=0$ give $\psi_6^2=\pm2^{-6}$ and $\chi_{10}^2=\pm2^{-24}$, and squaring $\bar\theta_5=0$ gives $25\cdot2^{46}\chi_{10}^6=\psi_6^{10}$, i.e. $25\cdot2^{-26}=2^{-30}$ up to sign, which is false. In case (iv), $\bar\theta_3=0$ gives $E_4=\mp4$ for $E_6=1$, and then $\bar\theta_4=0$, $\bar\theta_5=0$ determine non-zero rational numbers $A=\chi_{10}^2$ and $B=\chi_{10}^3$. A common zero requires $A^3=B^2$, and in each of the eight cases one checks $A^3\neq B^2$.
\end{proof}
\begin{remark}\label{rem:hsop-choice}
The proof uses only the restrictions of $\theta_1,\dots,\theta_5$ to $\delta_1$, 
and shows that they have no common zero on $\PP(4,6,10,12)\times\PP(4,6)$. So each $\theta_i$ 
may be changed by elements of $R^{\ge2}$ and by combinations of the preceding ones. 
Within this criterion the choice is constrained. A monomial $\prod_dI_d^{e_d}D^j$ 
with valuation 
$\vd=0$ lies in $R$, but its restriction lies in $\C[\bar a_4,\bar a_6]+(4u^3+27v^2)$: 
all $I_d$ have $\vd(I_d)\le0$ with equality only for $I_6=a_4$ and $I_9=a_6$, and the 
restriction of $D$ is divisible by $4u^3+27v^2$. On the locus $4u^3+27v^2=0$ the 
points with only $\chi_{10}\ne0$, or only $\chi_{12}\ne0$, must be excluded, so at least 
two parameters are not of this form; and excluding the points $(\chi_{10}=1,\,u=0)$ 
and $(\chi_{10}=1,\,v=0)$ needs restrictions containing $\chi_{10}^av^b$ and 
$\chi_{10}^au^b$, of weights divisible by $30$ and by $20$.
\end{remark}

\begin{remark}
The more obvious choice $(a_4^3,a_6^2,a'_{12},a_{20},a_{30})$ is not 
a system of parameters of $B(0)$: 
all five vanish at $\chi_{10}=\psi_4=\psi_6=0$, $2E_4^3+E_6^2=0$. 
Both $a_{12}$ and $a'_{12}$ are needed, so that their $\chi_{12}$-parts 
do not vanish simultaneously, and the terms $a_4^5$, $a_6^5$ are needed off $\chi_{10}=0$. 
Generic linear combinations of forms of the same weights also work.
\end{remark}

\begin{corollary}\label{cor:free}
The ring $R$ is a free $\C[\theta]$-module, and its Hilbert series satisfies
\[
H_R(t)=\frac{N(t)}{(1-t^{12})^3(1-t^{20})(1-t^{28})(1-t^{30})}
\]
with $N\in\Z_{\ge0}[t]$, $N(1)={\rm rank}_{\C[\theta]}R$ and $\deg N=114+a(R)=108$. 
Each $B(\nu)$ is a free module over $\C[\bar\theta_1,\dots,\bar\theta_5]$, 
with Hilbert series $n_\nu(t)/\bigl((1-t^{12})^3(1-t^{20})(1-t^{30})\bigr)$, $N=n_0+n_2+n_4+n_6$, and
\[
n_4(t)=t^{108}n_0(1/t),\qquad n_2(t)=t^{108}n_2(1/t),\qquad n_6(t)=t^{136}n_6(1/t).
\]
\end{corollary}

\begin{proof}
A Cohen--Macaulay graded module is free over the polynomial ring on any homogeneous system of parameters 
\cite[Prop.~1.5.15]{BH}, and the numerator of the Hilbert series counts the degrees of a basis; 
its degree is $\sum\deg\theta_i+a(R)$ \cite[\S4.4]{BH}. The decomposition follows from 
$H_R=(B_0+B_2+B_4+B_6)/(1-t^{28})$, which is Theorem~\ref{prop:octic}. 
The symmetries follow from Corollary~\ref{cor:duality}(d), 
with $\prod(1-t^{-d_i})=-t^{-86}\prod(1-t^{d_i})$ for the five 
weights $12,12,12,20,30$, and $B_{-2}(t)=t^{-28}B_6(t)$.
\end{proof}

\end{section}

\begin{section}{Generators and the Hilbert series}\label{sec:hilbert}
In this section we construct a set of generators of the ring $R$.

\subsection{The generators}\label{ss:gens}
We use the $26$ octic invariants of Table~\ref{tab:generators} in this section. 
Each is primitive and positive (Definitions~\ref{def:primitive} and~\ref{def:sign}): 
it is $[P]$ for the invariant $P$ in the table, and 
$\alpha_4=a_4$, $\alpha_6=a_6$, $\alpha_{12}=a_{12}$, $\alpha'_{12}=a'_{12}$, 
$\alpha_{20}=a_{20}$, $\alpha_{30}=a_{30}$. The $\alpha$, $\beta$, $\gamma$ 
are named after the Siegel modular forms of \cite{Tsuyumine} whose restrictions they are; 
the $r$ are not restrictions of Siegel modular forms. 
The invariants not given by a short product are defined by their expressions in 
$J_2,\dots,J_{10}$ in the ancillary file \url{https://arxiv.org/src/<id>/anc/generators.mpl}
which also lists the signs and contents; equivalently, by Tsuyumine's root formulas 
\cite[Ch.~V]{Tsuyumine}, normalised as in Remark~\ref{rem:rootconst}.
Let $I_2,\ldots,I_{10}$ denote the primitive invariants of degree $2,\ldots,10$
given in the ancillary file.
\begin{table}[ht]
\centering\small
\begin{tabular}{llll}
\toprule
weight & form & definition & $\vd\ge$\\
\midrule
$4,6$ & $\alpha_4,\alpha_6$ & $I_6$, $-I_9$ & $0$\\
$10$ & $\alpha_{10}$ & ancillary & $0$\\
$12$ & $\alpha_{12},\ \alpha'_{12},\ r_{12}$ & $I_4D$, Definition~\ref{def:a}, $[I_2^2D]$ & $0$\\
$14$ & $\beta_{14}$ & $I_7D$ & $2$\\
$16$ & $\alpha_{16},\ \beta_{16},\ r_{16}$ & ancillary, $I_{10}D$, $I_3I_7D$ & $0,2,0$\\%
$18$ & $\alpha_{18},\ r_{18}$ & ancillary, $I_3I_{10}D$ & $0$\\
$20$ & $\alpha_{20},\ \gamma_{20},\ r_{20}$ & Definition~\ref{def:a}, $I_2D^2$, $I_2I_7^2D$ & $0,4,0$\\
$22$ & $\beta_{22},\ \beta'_{22},\ r_{22}$ & $-I_5D^2$, ancillary, $I_2I_7I_{10}D$ & $2,2,0$\\
$24$ & $\alpha_{24},\ r_{24a},\ r_{24b},\ r_{24c},\ r_{24d}$ & ancillary, $I_2I_{10}^2D$, $I_{10}q_{26}$, $I_2q_6D^2$, $I_3\beta'_{22}$ & $0$\\
$28$ & $\beta_{28}$ & ancillary & $2$\\
$30$ & $\alpha_{30},\ r_{30}$ & Definition~\ref{def:a}, $I_{10}^2q_{25}$ & $0$\\
\bottomrule
\end{tabular}
\caption{The $26$ generators of $R$, as octic invariants of degree $3k/2$; each generator is the primitive positive form $[P]$ of the invariant $P$ listed ($q_6,q_{25},q_{26}$ are invariants of the indicated degrees, given in the ancillary file). The last column is a lower bound for the order along $\delta_1$, given by Lemma~\ref{lem:exactmu}.}\label{tab:generators}
\end{table}

\begin{remark}\label{rem:rootconst}
Write $\alpha_k^{\mathrm{Ts}},\beta_k^{\mathrm{Ts}},\dots\in M_k(\Gamma_3)$ for Tsuyumine's Siegel 
modular forms, and $\rho(\alpha_k^{\mathrm{Ts}}),\dots$ for the octic invariants given by his root 
formulas for their restrictions \cite[Ch.~V]{Tsuyumine} (with the corrections of the ancillary file, 
$a_0=1$, summation over distinct $\mathfrak{S}_8$-images, $D^{1/2}=\prod_{i<j}(r_i-r_j)$). Our generators, 
defined in Table~\ref{tab:generators} as primitive positive octic invariants, differ from these 
by rational constants:
\[
\alpha_4=\tfrac18\rho(\alpha_4^{\mathrm{Ts}}),\ \alpha_{10}=\tfrac18\rho(\alpha_{10}^{\mathrm{Ts}}),\ \alpha'_{12}=\tfrac12\rho(\alpha^{\prime\,\mathrm{Ts}}_{12}),\ \alpha_{16}=-\rho(\alpha_{16}^{\mathrm{Ts}}),\ \alpha_{18}=\tfrac14\rho(\alpha_{18}^{\mathrm{Ts}}),\ \alpha_{20}=\rho(\alpha_{20}^{\mathrm{Ts}}),
\]
\[
\beta'_{22}=\tfrac14\rho(\beta^{\prime\,\mathrm{Ts}}_{22}),\ \alpha_{24}=\tfrac14\rho(\alpha_{24}^{\mathrm{Ts}}),\ \beta_{26}=-\tfrac13\rho(\beta_{26}^{\mathrm{Ts}}),\ \beta_{28}=-\tfrac12\rho(\beta_{28}^{\mathrm{Ts}}),\ \alpha_{30}=\rho(\alpha_{30}^{\mathrm{Ts}}),
\]
and $[q_6]=-\frac1{12}q_6^{\mathrm{Ts}}$, $[q_{25}]=q_{25}^{\mathrm{Ts}}$, $[q_{26}]=q_{26}^{\mathrm{Ts}}$, 
where $q_d^{\mathrm{Ts}}$ is the root expression for $q_d$ in the ancillary file. 
The others are products of $I_d$ and $D$; for instance $\alpha_{12}=I_4D$ with 
$I_4=\frac1{21}(J_4-16J_2^2)$, $\beta_{14}=[I_7D]$, and the generator $\gamma_{24}=[I_8D^2]$ of $T$.
Note that $\beta_{26}$ and $\gamma_{24}$ are not in Table 1.
\end{remark}

\begin{proposition}\label{prop:gens-in-R}
The $26$ forms of Table~\ref{tab:generators} satisfy the criterion of 
Lemma~\ref{lem:exactmu}, and its variant with $N$ replaced by $N+\vd/2$ 
for the orders listed in the table. Hence they lie in $R$, with the orders listed.
\end{proposition}

\subsection{The Hilbert series}
\begin{theorem}\label{thm:hilbert}
The numerator in Corollary~\ref{cor:free} is
\begin{multline}\label{eq:N}
N(t)=1+t^{4}+t^{6}+t^{8}+2t^{10}+2t^{12}+3t^{14}+6t^{16}+6t^{18}+10t^{20}+13t^{22}+19t^{24}\\
+20t^{26}+29t^{28}+36t^{30}+41t^{32}+51t^{34}+61t^{36}+68t^{38}+82t^{40}+90t^{42}+98t^{44}\\
+112t^{46}+118t^{48}+123t^{50}+132t^{52}+136t^{54}+136t^{56}+138t^{58}+139t^{60}+133t^{62}\\
+130t^{64}+125t^{66}+113t^{68}+109t^{70}+97t^{72}+85t^{74}+77t^{76}+68t^{78}+55t^{80}+48t^{82}\\
+41t^{84}+31t^{86}+25t^{88}+21t^{90}+13t^{92}+12t^{94}+7t^{96}+5t^{98}+4t^{100}+3t^{102}\\
+t^{104}+t^{106}+t^{108}.
\end{multline}
It has $N(1)=2880$, and $n_\nu(1)=720$ for each $\nu\in\{0,2,4,6\}$.
\end{theorem}
\begin{proof}
By Corollary~\ref{cor:free} it suffices to determine $n_0,n_2,n_4,n_6$, and by the symmetries there each is determined by finitely many dimensions:
\begin{center}
\begin{tabular}{lll}
\toprule
piece & data used & computed as\\
\midrule
$n_0$, exponents $\le44$ & $\dim B(0)_k$, $k\le44$ & $\dim R_k-\dim R^{\ge2}_k$\\
$n_0$, exponents $\ge46$ & $n_0(t)=t^{108}n_4(1/t)$; $\dim B(4)_k$, $k\le62$ & $\dim R^{\ge4}_k-\dim\omega_{k-22}$\\
$n_2$ & self-dual about $54$; $\dim B(2)_k$, $k\le54$ & $\dim R^{\ge2}_k-\dim R^{\ge4}_k$\\
$n_6$ & self-dual about $68$; $\dim B(6)_k$, $k\le68$ & $\dim\omega_{k-22}-\dim R_{k-28}$\\
\bottomrule
\end{tabular}
\end{center}
(We used $R^{\ge6}_k=\chi_{28}\omega_{k-22}$ and $R^{\ge 8}_k=\chi_{28}R_{k-28}$.) 
By Theorem~\ref{prop:octic}, $R^{\ge2j}_k=D^j\{J\in \mathcal{I}_{3k/2-14j}:\vd(J)\ge-2j/3\}$, 
so every one of these dimensions is the dimension of a space of octic invariants of degree at 
most $67$, namely the invariants $J \in \mathcal{I}_d$ whose expansion $J(f_s)$  
on the family (\ref{eq:family})
vanishes to order $\geq k/2-5j$ in $s$. Equivalently, the table needs $r_j(k)=\dim R^{\ge2j}_k$ 
for $j=0$, $k\le44$; $j=1$, $k\le54$; $j=2$, $k\le62$; and $j=3$, $k\le68$. 
Each of these is determined by matching bounds.

\emph{Upper bounds.} A basis of $I_d$ is evaluated on random families \eqref{eq:family} 
modulo a prime $p_0$, and the conditions $c_n=0$ ($n<k/2+j$) are imposed. Sampling 
finitely many families, and reducing modulo $p_0$, can only lose conditions, 
so the resulting kernel dimensions are upper bounds for $r_j(k)$.

\emph{Lower bounds.} We exhibit enough elements whose membership in $R^{\ge2j}_k$ is 
certified exactly. Since $\vd$ is a valuation, a product of forms of certified orders 
$o_i$ has order $\ge\sum o_i$; the $26$ generators are certified with their orders 
($0$, or $2$ for $\beta_{14},\beta_{16},\beta_{22},\beta'_{22},\beta_{28}$, and $4$ for 
$\gamma_{20}$; Proposition~\ref{prop:gens-in-R}), and $\chi_{28}$ has order $8$. 
Recursively, $P_j(k)$ is spanned by $P_{j+1}(k)$, by the products 
$g\cdot P_{\max(0,j-o_g/2)}(k-w_g)$ over the generators $g$, and by $\chi_{28}P_0(k-28)$. 
A modulo $p$ search shows that for $k\le68$ these products already span $R^{\ge2j}_k$ except at 
$(k,j)=(22,1),(24,2),(26,2),(30,3),(32,2),(36,3)$, where one element is missing each time. 
At these six places we compute $R^{\ge2j}_k$ exactly: the exact truncated expansions of 
the generators on the family \eqref{eq:family} (normalised $g_0=g_5=u=1$, which is 
faithful on each isotypic piece by homogeneity, isobaricity and the $(u,v)$-weight) give, 
for the monomials of weight $k$, the coefficients of $s^{k/2},\dots,s^{k/2+j-1}$, 
and the iterated kernels are computed over $\Q$; for every element in the kernel 
we check that it has
a vanishing truncated expansion. (At $k=30,32,36$ the monomials not involving 
$\beta_{28},\alpha_{30},r_{30}$ already suffice.) Adding these certified elements 
to the recursion, the rank of $P_j(k)$ at random octics modulo $p$ 
(a lower bound for its rank over ${\QQ}$) 
equals the upper bound for every $(k,j)$ in the list above.

Hence all dimensions in the table are exact, and $N$ is as stated.
\end{proof}

\begin{remark} There are a number of checks.\label{rem:hilbert-checks}
\begin{enumerate}[label=(\roman*)]
\item The sequence $(\dim R_{2k})_{k\geq 0}$ starts with
\begin{multline*}
1,0,1,1,1,2,5,3,9,9,14,19,32,30,55,63,83,107,151,158,236,271,335,411,\dots,
\end{multline*}
in agreement with the direct computation of $\{J\in I_{3k/2}:\vd(J)\ge0\}$ for $k\le44$.
\item $N$ is not palindromic, so $R$ is not Gorenstein \cite{St}.
\item It agrees with the generating functions given by  Tsuyumine \cite{Tsuyumine}: 
$B(\nu)_k\cong\chi_{28}^{-1}\bar A(\nu+8)_k$ in his notation, checked for $k\le44$; 
the resulting series agree as rational functions.
\item $N(1)/(12^3\cdot20\cdot28\cdot30)=2880/29030400=1/10080$, which is the degree $\int_{\Hb}\lambda^5$ 
, calculated by Faber, see (\ref{ss:intersection-nos}) and \cite{Faber}.
\end{enumerate}
\end{remark}
\subsection{Generators and relations}\label{ss:generators}
\begin{theorem}\label{prop:generators}
The $26$ forms of Table~\ref{tab:generators} generate $R$. More precisely, there is a set of $2880$ monomials $b$ in these forms, of weights $\le108$, which is a basis of $R$ as a free $\C[\theta]$-module.
\end{theorem}

\begin{proof}
The forms lie in $R$ by Lemma~\ref{lem:exactmu}. Degree by degree one finds monomials $b$ such that the products $\theta^\alpha b$ of weight $k$ have rank $\dim R_k$ at random octics modulo a prime $p_0$, for all $k\le108$. A rank modulo $p_0$ is at most the rank over $\Q$, so these products are linearly independent, and since $\dim R_k$ is known (Theorem~\ref{thm:hilbert}) they span $R_k$. Their number in each weight is the coefficient of $N(t)$, so they form a basis of $R/\theta R$ in weights $\le108$, which is all of $R/\theta R$ since $\deg N=108$. By the graded Nakayama lemma 
they generate $R$ as a $\C[\theta]$-module, and $\theta_1,\dots,\theta_6$ are polynomials in the $26$ forms.
\end{proof}

Modulo $p$ the ideal of relations among the $26$ generators is minimally generated by $190$ relations, 
of weights $32$ to $60$. Over ${\QQ}$ the $136$ relations of weight $\leq  46$ lift to minimal relations, 
and there are no minimal relations of weight $> 60$.

One of the six relations of weight $32$ is the binomial 
$\beta_{14}r_{18}=\beta_{16}r_{16}$, both sides being $I_3I_7I_{10}D^2$; 
the others are dense in the given generators.

\subsection{Integral generators}\label{ss:integralgens}
Let $R_\Z=R\cap\Z[a_0,\dots,a_8]$ be the ring of hyperelliptic modular 
forms that are integral as octic invariants, 
and $R_{\Z,k}$ its weight~$k$ part, a lattice of rank $\dim R_k$. For a set $g$ of forms in 
$R_\Z$ write $\Z[g]_k\subset R_{\Z,k}$ for the span of the monomials of weight $k$ in $g$. 
The $26$ generators are primitive, so they lie in $R_\Z$, and one may ask whether 
they generate $R_\Z$ after inverting a few small primes. The free basis of 
Theorem~\ref{prop:generators} does not answer this: the products $\theta^\alpha b$ 
span a sublattice of $R_{\Z,k}$ whose index is divisible by many primes 
(for instance $73,149,773,827,1657,2099,2213,16693$ in weights $\le50$), 
although the $26$ generators do generate $R_\Z\otimes\Fp_p$ in the weights concerned. 
Generation has to be tested on all monomials.

\begin{proposition}\label{prop:integralgens}
\begin{enumerate}[label=(\alph*)]
\item For $k\le32$ the only primes $p>7$ dividing $[R_{\Z,k}:\Z[g]_k]$, $g$ the set of 
$26$ generators of Table~\ref{tab:generators}, 
are $p=11$ \textup{(}$k=16,20,22,\dots,30$\textup{)}, 
$p=1741$ \textup{(}$k=24,28,30$\textup{)} and $p=443$ \textup{(}$k=28$\textup{)}.
\item The forms
\begin{align*}
g_{16}&=\tfrac1{11}\bigl(\beta_{16}+2\alpha_{16}+\alpha_6\alpha_{10}\bigr),\\
g_{24}&=\tfrac1{1741}\bigl(r_{24d}+199\,r_{24c}+435\,r_{24b}-116\,r_{24a}+703\,\alpha_{24}-787\,r_{12}^2+\cdots\bigr),\\
g_{28}&=\tfrac1{443}\bigl(\beta_{28}+217\,\beta_{14}^2-24\,\alpha'_{12}g_{16}-197\,\alpha'_{12}\alpha_{16}+\cdots\bigr)
\end{align*}
lie in $R_\Z$; the dots stand for integral combinations of products of generators of 
lower weight \textup{(}$26$ and $37$ terms in all).
\item Let $g'$ be obtained from the $26$ generators by replacing 
$\beta_{16},r_{24d},\beta_{28}$ by $g_{16},g_{24},g_{28}$. 
Then $g'$ generates $R$, and $[R_{\Z,k}:\Z[g']_k]$ is a product of powers of $2,3,5,7$ for all $k\le50$.
\item Let $p\in\{11,443,1741\}$. There are monomials $b'$ in $g'$, of weights $\le108$ 
and with $N_k$ of them in weight $k$ \textup{(}$N_k$ the coefficient of $t^k$ in $N(t)$\textup{)}, 
such that for every $k\le108$ the products $\theta^\alpha b'$ of weight $k$ are a 
basis of $R_{\Z,k}\otimes\Fp_p$. In particular the monomials in $g'$ span $R_{\Z,k}\otimes\Fp_p$ for $k\le108$.

\end{enumerate}
\end{proposition}

\begin{proof}[Method]
(a), (c) For $n$ integral octics $f_1,\dots,f_n$ with $n=\dim R_k$
 let $L\subset\Z^n$ be the lattice spanned by the value vectors 
$(m(f_1),\dots,m(f_n))$ of the monomials $m$ of weight~$k$. 
If $L$ has rank $n$, evaluation at the $f_i$ is injective on $R_k$ and 
$\det L=[R_{\Z,k}:\Z[g]_k]\times \det(\text{values of a }\Z\text{-basis of }R_{\Z,k})$, 
so the index divides $\det L$. We compute $\det L$ exactly using the Hermite normal form
for three random sets of octics with coefficients in the interval 
$[-30,30]$ and factor the greatest common divisor. Apart from $11,443,1741$ 
the only prime $>7$ that occurs is $19$ in weight $10$, but this an artefact of the points: 
the test (d) shows that $19$ is not a defect, while the primes $11,443,1741$ are. 
For $34<k\le50$ the Hermite normal form is a bit too slow; instead, by Cauchy--Binet, 
$\det(VC)$ for the $n\times M$ value matrix $V$ and a random integer 
$M\times n$ matrix $C$ is a combination of the maximal minors of $V$, 
so the index divides the greatest common divisor of these determinants 
over two choices of $C$ and five point sets with coefficients in 
the interval $[-6,6]$. For $g'$ the only primes $>7$ that occur up to weight $50$ 
are $11,13,17,19,23,29,31$; the test (d), carried out modulo each of them up to weight 
$50$, shows they are artefacts of the points. 

(b) The numerators were found as kernel vectors modulo $p$ and lifted with 
coefficients in $(-p/2,p/2)$; divisibility by $p$ was verified using 
the Galois rings $\mathrm{GR}(p^e, r) = ({\ZZ}/p^e)[x]/(F)$, with $F$ monic of degree $r$ 
and irreducible modulo $p$. Indeed, it was done at random points 
of $\mathrm{GR}(p^2,r)$, as for the contents in \S\ref{ss:gens}, 
and exactly at all integral octics used in (a) and (c). 
Since $\beta_{16},r_{24d},\beta_{28}$ have coefficient $1$, $g'$ generates $R$. 

(d) Weight by weight, we evaluate at random points over $\Fp_{p^3}$ 
the products $\theta^\alpha b'$ with $b'$ already chosen in lower weight, 
followed by the generators of weight $k$ and the products $g'_ib'$; 
reducing the value matrix to echelon form, the first $\dim R_k-N_k$ columns 
are independent and the new $b'$ are the next pivot columns. 
In every weight $k\le108$ the rank is $\dim R_k=\dim R_{\Z,k}\otimes\Fp_p$. 
A rank modulo $p$ at points over $\Fp_{p^3}$ is at most the rank of 
$R_{\Z,k}\otimes\Fp_p$, so this proves (d). 

Without the corrections, the same test fails modulo $11$ in weights $16$, $20$ and $22$.
\end{proof}

\begin{conjecture}\label{conj:integralgens}
The $26$ forms $g'$ generate $R_\Z[1/210]$ as a $\Z[1/210]$-algebra; equivalently, their reductions generate $R_\Z\otimes\Fp_p$ for every prime $p\ge11$.
\end{conjecture}

For $p\ge11$, Kawamata--Viehweg vanishing in characteristic $p$ (Remark~\ref{only-inputs}) identifies $R_\Z\otimes\Fp_p$ with the ring of modular forms on $\Hb\otimes\Fp_p$ and shows, by the proof of Theorem~\ref{thm:CM}, that this ring is Cohen--Macaulay with the Hilbert series of Theorem~\ref{thm:hilbert}. So the conjecture says that $g'$ generates that ring, and it reduces to a finite computation for each $p$:

\begin{corollary}\label{cor:integralgens}
Let $p\ge11$, and assume that $R_\Z\otimes\Fp_p$ is Cohen--Macaulay \textup{(}which follows from Kawamata--Viehweg vanishing on $\Mb\otimes\Fp_p$\textup{)} and that $\theta$ is a system of parameters modulo $p$ \textup{(}true for $p\ne19,22326710047$, by a Gr\"obner basis computation; for these two primes replace $\theta_4$ by $\alpha_{20}-\alpha_4^5$\textup{)}. If the monomials in $g'$ span $R_{\Z,k}\otimes\Fp_p$ for all $k\le108$, then $g'$ generates $R_\Z\otimes\Fp_p$, and $R_\Z\otimes\Fp_p$ is free over $\Fp_p[\theta]$. This holds for $p=11,443,1741$.
\end{corollary}

\begin{proof}
Over $\Fp_p$ the ring is free over $\Fp_p[\theta]$ by the Cohen--Macaulay property, so $R_\Z\otimes\Fp_p/(\theta)$ has Hilbert series $N(t)$, of degree $108$, and is spanned by the monomials in $g'$ of weight $\le108$. The $\theta_i$ are polynomials in $g'$, so the graded Nakayama lemma gives generation. For $p=11,443,1741$ apply Proposition~\ref{prop:integralgens}(d).
\end{proof}

Hence Conjecture~\ref{conj:integralgens} holds, given vanishing, for all $p\ge11$ except those dividing $[R_{\Z,k}:\Z[g']_k]$ for some $52\le k\le108$, a finite set; the original generators fail only at $11$, $443$ and $1741$ for $k\le32$. Computing these indices for $k\le108$ (for instance through $R/\theta R$ rather than through all monomials) would settle the conjecture, given vanishing.

\end{section}
\begin{section}{Pulling back Siegel modular forms via Torelli}\label{sec:TinsideR}
\subsection{Pulling back along Torelli.}
Write $R(\Gamma_3)=\bigoplus_kM_k(\Gamma_3)$ and $\rho\colon R(\Gamma_3)\to R$ 
for the pull-back along the Torelli morphism, with image the graded subring $T$ of $R$. 

\begin{theorem}\label{thm:normalisation}
The ring $R$ is a finite $T$-module, and $R$ is the integral closure of $T$ in its fraction field. 
Hence $\Proj R$ is the normalisation of the Torelli image of $\Hb$ in the Satake
compactification $\A_3^*$.
\end{theorem}

\begin{proof}
Let $f\colon\Hb\to\A_3^*$ be the extended Torelli morphism, $Z$ its image and ${L}$ 
the determinant Hodge line bundle on $\A_3^*$, an ample line bundle with $f^*L={\LL}$.
We may replace ${L}$ by a power ${L}^n$ that is a line bundle and argue with the Veronese subrings
of sections of  powers of ${L}^n$, \cite[III.1.3]{BouAC}.
Put $S=\bigoplus_{k\ge0}H^0(Z,{L}^k|_Z)$.

(i) We claim that $R$ is a finite $S$-module. Indeed $R_k=H^0(Z,f_*\mathcal O\otimes L^k)$ by 
the projection formula (with $f_*$ taken on coarse moduli spaces), $f_*\mathcal O$ 
is coherent since $f$ is proper, and for a coherent sheaf $\mathcal F$ on a projective 
scheme with ample $L$ the module $\bigoplus_{k\ge0}H^0(\mathcal F\otimes L^k)$ is 
finitely generated over the section ring of $L$: it agrees in all large degrees with a 
finitely generated graded module $M$ with $\widetilde M=\mathcal F$, 
and its pieces are finite-dimensional \cite[II, Prop.~5.15 and Ex.~5.9]{Ha77}.

(ii) Next, we claim that $S$ is a finite $T$-module. 
By definition $T_k$ is the image of the map
$M_k(\Gamma_3)=H^0(\A_3^*,L^k)\to H^0(Z,L^k|_Z)$, and this map is surjective 
for $k\gg0$ by Serre vanishing of $H^1(\A_3^*,\mathcal I_Z\otimes L^k)$, where $I_Z$
denotes the ideal sheaf of $Z$. 
So $S_k=T_k$ for $k\ge k_0$. 
Then every homogeneous element $s\in S$ of positive degree has $s^N\in T$ 
for $N\gg0$, so $S$ is integral over $T$; being finitely generated, it is finite over~$T$.

Hence $R$ is finite over $T$, and $T$ is finitely generated. 
The Torelli map is injective on $\Hc$, so $\Proj R\to\Proj T$ is finite and birational, 
and $R$ and $T$ have the same graded fraction field. 
Since $R$ is normal as $\overline{\mathcal{H}}_3$ is, 
it is the integral closure of $T$.
\end{proof}

\begin{proposition}\label{prop:siegelgens}
\begin{enumerate}[label=(\alph*)]
\item We have $\ker\rho=\chi_{18}R(\Gamma_3)$, so $R(\Gamma_3)/\chi_{18}R(\Gamma_3)\cong T$.
\item If $t_1,\dots,t_n$ are homogeneous generators of the algebra $T$ 
and $F_i\in R(\Gamma_3)$ are lifts, $\rho(F_i)=t_i$, then $\chi_{18},F_1,\dots,F_n$ 
generate $R(\Gamma_3)$. If the $t_i$ are minimal and $\chi_{18}$ is not in the 
subalgebra generated by forms of weight $<18$, this generating set is minimal.
\end{enumerate}
\end{proposition}

\begin{proof}
(a) The divisor of $\chi_{18}$ on $\A_3$ is the hyperelliptic locus, with multiplicity one as shown by
Igusa; so a form vanishing on it is divisible by $\chi_{18}$, since the quotient is holomorphic 
by the Koecher principle. Statement (b) follows by the  graded Nakayama lemma: 
if $A$ is the subalgebra generated by $\chi_{18}$ 
and the $F_i$, then with $M=R(\Gamma_3)$ we have $A+\chi_{18}M=M$, 
hence $M_k\subset A_k+\chi_{18}M_{k-18}$, and induction 
on $k$ gives $M=A$. To see minimality we observe that
 a relation expressing $F_i$ in the others would restrict 
to one expressing $t_i$ in the other $t_j$ (as $\rho(\chi_{18})=0$).
\end{proof}

\subsection{The local structure of $Z$}\label{ss:torelli}

Let $t\colon\Hb\to\A_3^*$ be the (extended) 
Torelli morphism, $Z$ its image and ${\LL}$ the Hodge bundle as above. 
By Theorem~\ref{thm:normalisation}, $\Proj R$ is the normalisation  $\widetilde{Z}$
with canonical morphism $\varpi\colon\widetilde Z\to Z$, 
and $T$ is the image of $R(\Gamma_3)$. 
The non-normality of $T$ lies over the locus $Z \cap (\A_{2,1})$ of products, 
where $\delta_1$ maps $6:1$, one sheet for each Weierstrass point.

The difference between $R$ and $T$ is measured by the sheaf
$\mathcal{Q}$ defined by the short exact sequence
\[
0\longrightarrow\mathcal O_Z\longrightarrow\varpi_*\mathcal O_{\widetilde Z}
\longrightarrow\mathcal Q\longrightarrow0,
\]
which in $\A_3$ is supported on the locus $\mathcal{A}_{2,1}$ of products, 
over which $\Delta_1$ maps six-to-one. At a general point of $\mathcal{A}_{2,1}$,
the space $Z$ 
has six smooth sheets with an ordinary $6$-fold point transversally, 
so $\mathcal Q$ only sees the orders $0,2,4$ along $\delta_1$.

\medskip

Let $j\colon\A_2\times\A_1\to\A_3$, given by $(X,E)\mapsto X\times E$; 
it is finite and unramified onto $\mathcal{A}_{2,1}$, 
injective away from $\A_{1,1}\times\A_1$, 
where three branches meet. We can analyze everything on the Siegel upper half spaces, with 
$\mathfrak H_2\times\mathfrak H_1\subset\mathfrak H_3$: 
write $\tau=\begin{psmallmatrix}\tau'&z\\ z^t&\tau_{33}\end{psmallmatrix}$, 
with $z=(\tau_{13},\tau_{23})^t$ a coordinate on the normal space 
$N=\mathbb E_2^\vee\otimes\mathbb E_1^\vee$ of $j$. 
The Torelli map sends $\Delta_1$ onto $\mathcal{A}_{2,1}$; composed with the gluing map $n$ 
it is $j$ after forgetting the marked point, 
$\overline{\mathcal A}_{2}[w]\times\overline{\mathcal{M}}_{1,1}\to\A_2^*\times\A_1^*$, 
of degree~$6$, one sheet of $\Delta_1$ for each Weierstrass point $w$ of 
the genus~$2$ curve. On normal bundles it sends $\psi_w^\vee\otimes\psi_0^\vee$ 
to $N$ by the dual of the evaluation maps $\mathbb E_2\to\psi_w$ and 
$\mathbb E_1\to\psi_0$ (the derivative of the period map at a 
separating node; and since the elliptic involution 
$\epsilon$ maps $\tau\mapsto-\tau$ and $z\mapsto-z$, the sheet is 
$z=\tau\,\ell_w\otimes e+O(\tau^3)$ with $\ell_w\in\mathbb E_2^\vee$ the evaluation at $w$.

Let $x=j(X,E)$ with $X$ the Jacobian of a smooth genus~$2$ curve $C$ and $E$ smooth. 
Near $x$, the variety $Z$ is the union of six smooth sheets $S_w$, 
one for each Weierstrass point $w$ of $C$, each containing $\mathcal{A}_{2,1}$. 
The sheet $S_w$ is the image of a neighbourhood of $(C,w;E)$ in $\Hb$, 
and it is tangent to the line $\ell_w\otimes e\subset N$.
The six lines are the zeros of the universal sextic $f$ on $\mathbb P(\mathbb E_2^\vee)$. 
So the tangent cone of $Z$ along $\mathcal{A}_{2,1}$ is $\{f(z)=0\}$, and transversally 
$Z$ has an ordinary $6$-fold point. Its local equation $\chi_{18}$ has 
the form $u\,f(z)+O(|z|^7)$ with $u$ a unit.

\emph{The sheaf $\mathcal Q$.} 
An element of $\varpi_*\mathcal O_{\widetilde Z}$ near a general point 
$x\in\mathcal{A}_{2,1}$ is a tuple $(g_w)$ of functions on the six sheets; 
elements of $R$ are even in the sheet parameter $\tau$, because of the involution $\epsilon$. 
Say $(g_w)$ has order $\ge\nu$ if each $g_w$ does, and call $(\tau^{-\nu}g_w|_{\tau=0})_w$ 
its leading coefficients, sections of $\psi_w^{\nu}\otimes\psi_0^\nu$ over $\mathcal{A}_{2,1}$ near $x$. 
For a binary form $\varphi$ of degree $\nu$ on $N$ put $\Ev(\varphi)=(\varphi(\ell_w\otimes e))_w$.
We summarize.

\begin{proposition}\label{prop:Q}
Let $x\in\mathcal{A}_{2,1}$ be $j(X,E)$ as above, $\nu\ge0$ even, and 
$g\in(\varpi_*\mathcal O_{\widetilde Z})_x$ of order $\ge\nu$ with leading coefficients $a=(a_w)$.
\begin{enumerate}[label=(\alph*)]
\item If $g\in\mathcal O_{Z,x}$ and $\nu\le4$, then $g$ is the restriction of a germ 
$G=\sum_{\mu\ge\nu}G_\mu$ on $\A_3$ with $G_\mu$ homogeneous of degree $\mu$ in $z$, 
and $a=\Ev(G_\nu)$ for a unique binary form $G_\nu$ of degree $\nu$.
\item If $a=\Ev(\varphi)$, then $g-\varphi(z)$ has order $\ge\nu+2$.
\item If $\nu\ge6$, then $g\in\mathcal O_{Z,x}$.
\end{enumerate}
Hence, for the filtration of $\mathcal Q$ by the order, the graded piece
$\operatorname{gr}_\nu\mathcal Q$ is the cokernel of 
$\Ev\colon\Sym^\nu N^\vee\to\bigoplus_w\psi_w^\nu\otimes\psi_0^\nu$ 
on $\mathcal{A}_{2,1}$ near $x$. It is locally free of rank $5,3,1$ for $\nu=0,2,4$, and zero for $\nu\ge6$.
\end{proposition}

\subsection{The Torelli image along $\delta_1$}\label{sec:boundary}
In this section we will deduce that $R^{\ge6}\subset T$ and $\chi_{28}R\subset T$.
For this we will need that $T$ is Cohen--Macaulay; this will follow from a
result of Runge that the ring of Siegel modular forms $R(\Gamma_3)$  is Cohen--Macaulay. We will see
that it implies
$R_k/T_k=H^0(Z,\mathcal Q(k))$ for all $k$ (Theorem~\ref{thm:TCM}).

Runge describes the ring $R(\Gamma_3)$ as a quotient of the ring $R(\Gamma_3[2,4])$ of Siegel modular
forms of degree $3$ and level $(2,4)$. This ring is generated by  the eight theta constants of second order
$f_a(\tau)=\theta\bigl[\begin{smallmatrix}a\\0\end{smallmatrix}\bigr](2\tau)$ with  $a\in \{0,1\}^3$.
Let $\C[F_a]$ be the polynomial ring in eight variables, graded by $\deg F_a=1/2$, and
$\psi\in\C[F_a]_{8}$ the Schottky theta relation of degree $16$ in the $F_a$
(equal to $(\Theta_{16}-\Theta_8^2)/1344$, with  $\Theta_{16}$ and $\Theta_8^2$ the theta series of the
even unimodular lattices of rank $16$).
The finite group $H_3\subset\mathrm{GL}_8(\C)$ generated by the action of
$\Gamma_3$ on the $f_a$ leaves $\psi$ invariant, and
\[
\textstyle\bigoplus_k M_k(\Gamma_3^*(2,4))=\bigl(\C[F_a]/(\psi)\bigr)^{\mathrm{ev}},\qquad R(\Gamma_3)=\C[F_a]^{H_3}/(\psi)
\]
\cite[Thm.~2.8, Thm.~6.2]{Ru1}; normality of the hypersurface $\C[F_a]/(\psi)$ follows from
Serre's criterion, since its singular locus lies over the reducible locus, of codimension
$2$ \cite[\S\S5--6]{Ru1}. Since a ring of invariants of a finite group acting on a
Cohen--Macaulay ring is Cohen--Macaulay, and $\psi$ is an invariant non-zero-divisor,
the ring $R(\Gamma_3)$ is Cohen--Macaulay \cite[Cor.~6.3]{Ru1}; this corrects
\cite{TsNCM2}. Its Hilbert series is $(1-t^{8})$ times the Molien series of
$H_3$ (in the variable $t^{1/2}$), computed in \cite[\S4]{Ru2},
independently of \cite{Tsuyumine} and in agreement with it.

\begin{theorem}\label{thm:TCM}
\begin{enumerate}[label=(\alph*)]
\item The graded ring $T=M(\Gamma_3)/\chi_{18}M(\Gamma_3)$ is Cohen--Macaulay of dimension $6$,
and $Z$ is Cohen--Macaulay. For every $k$, we have $T_k=H^0(Z,\mathcal O_Z(k))$ and
$H^i(Z,\mathcal O_Z(k))=0$ for $0<i<5$, where $\mathcal O_Z(k)$ is the sheaf of modular
forms of weight $k$ on $Z$, and we have the exact sequence
\[
0\longrightarrow T_k\longrightarrow R_k\longrightarrow H^0(Z,\mathcal Q(k))\longrightarrow0 .
\]
\item We have the inclusion $R^{\ge6}\subset T$. In particular $\chi_{28}R\subset T$.
\end{enumerate}
\end{theorem}

\begin{proof}
(a) The form $\chi_{18}$ is a non-zero-divisor, so $T$ is Cohen--Macaulay of dimension $6$
(Proposition~\ref{prop:siegelgens}(a)), and so are its localisations.
A graded Cohen--Macaulay ring $T$ of dimension $6$ has $H^i_{\mathfrak m}(T)=0$
for $i<6$, which gives $T_k=H^0(Z,\mathcal O_Z(k))$ and $H^i(Z,\mathcal O_Z(k))=0$
for $0<i<5$. The same holds for $R$ (Theorem~\ref{thm:CM}),
so $H^1(Z,\varpi_*\mathcal O_{\widetilde Z}(k))=0$, and the long exact sequence gives the short one.

(b) Let $J\in R^{\ge6}_k$, a section of $\varpi_*\mathcal O_{\widetilde Z}(k)$ by
Theorem \ref{thm:normalisation}.
Since $Z$ is Cohen--Macaulay, in particular satisfies Serre's condition $S_2$, 
and $\varpi_*\mathcal O_{\widetilde Z}$
is torsion free, $J$ lies in $H^0(Z,\mathcal O_Z(k))=T_k$ as soon as it lies in
$\mathcal O_{Z,x}$ at the generic points $x$ of the divisors of $Z$.
Off $\mathcal{A}_{2,1}$ and the boundary $\A_2^*$, which has codimension $2$, the
variety $Z$ is normal: there $Z$ is the image of the smooth hyperelliptic curves
(curves with a non-separating node map to the boundary), on which the Torelli morphism
is injective and an immersion on coarse spaces.
At the generic point of $\mathcal{A}_{2,1}$, the element 
$J$ has order $\ge6$ on each of the six sheets,
so $J\in\mathcal O_{Z,x}$.
Finally $R^{\ge8}=\chi_{28}R$ (Theorem~\ref{prop:octic}).
\end{proof}

So $R/T\cong\bigoplus_kH^0(Z,\mathcal Q(k))$ as graded $T$-modules, and $\mathcal Q$
is filtered by the order along $\delta_1$ with graded pieces of ranks $5,3,1$ at a
general point of $\mathcal{A}_{2,1}$ (Proposition~\ref{prop:Q}). 
\end{section}
\begin{section}{Siegel Modular forms of Degree $3$}

We show that we can lift the octic invariants $\alpha_4,\dots,\alpha_{30}$ of Table~\ref{tab:generators} 
to invariants of ternary quartics that define Siegel modular forms of degree $3$
by means of the criterion of regularity  \cite[Section 11]{CFG-Selecta}. This shows that
these hyperelliptic modular forms lie in $T$. 
We thus do not use Tsuyumine's results.

Let $Q=x_2^2-x_1x_3$, a smooth conic parametrised by $(x_1,x_2,x_3)=(u^2,uv,v^2)$. 
For a ternary quartic $G$ the substitution $f=G(u^2,uv,v^2)$ defines a binary octic; 
in this way every octic arises,  
and $G\mapsto f$ identifies quartics modulo $Q\cdot(\text{conics})$ with octics. 
The subgroup $\mathrm{SO}(Q)\cong\mathrm{PGL}_2$ acts compatibly on $G$ and, 
through $\Sym^2$, on $f$. For an invariant $I$ of ternary quartics write 
$$
I(Q^2+sG)=\sum_{j\ge0}c_j(I)(G)\,s^j\, .
$$

\begin{lemma}\label{lem:orderinduction}
If $c_i(I)=0$ for all $i<j$ and all $G$, then $c_j(I)(G)$ depends only on $f$, and it is an invariant of binary octics of degree $j$.
\end{lemma}

\begin{proof}
If $G'=G+QH$ with $H$ a conic, then $Q^2+sG'=(Q+\tfrac s2H)^2+s(G-\tfrac{s}{4}H^2)$. 
Nondegenerate quadratic forms over $\C[[s]]$ are equivalent, 
so $Q+\frac s2H=Q\circ g_s$ with $g_s\in\GL_3(\C[[s]])$, $g_0=1$. 
Hence $Q^2+sG'=(Q^2+sG_s)\circ g_s$ with $G_s=(G-\frac s4H^2)\circ g_s^{-1}\equiv G\pmod s$, 
and $I(Q^2+sG')=\det(g_s)^{e}I(Q^2+sG_s)$ for some $e$. By assumption 
$I(Q^2+sG_s)=s^j\bigl(c_j(I)(G_s)+O(s)\bigr)=s^j\bigl(c_j(I)(G)+O(s)\bigr)$, 
and comparing coefficients of $s^j$ gives $c_j(I)(G')=c_j(I)(G)$. 
So $c_j(I)$ is a function of $f$; it is homogeneous of degree $j$ in $G$, hence in $f$, 
and invariant under $\mathrm{SO}(Q)$, i.e.\ under $\SL_2$ acting on $f$.
\end{proof}

So, inductively, $c_j(I)=0$ can be checked by evaluating at finitely many octics that separate 
the invariants of degree $j$. By \cite[Thm.~11.6]{CFG-Selecta} (with $\rho=(k,k,k)$, $d=3k$, $m=3k/2$, $n=0$), 
an invariant $I$ of degree $3k$ is the image of a Siegel modular form $F_I$ of weight $k$ if and only if 
$c_j(I)=0$ for $j<3k/2$; and then, by \cite[Prop.~11.1]{CFG-Selecta}, $\rho(F_I)$ is a nonzero constant 
multiple of the octic invariant $c_{3k/2}(I)$. 

For the discriminant $I_{27}$ of ternary quartics, $c_j(I_{27})=0$ for $j<14$ and $c_{14}(I_{27})=\alpha D$ 
with 
$$
\alpha=-2^{-38} 3^{-8} 5^{-9} 7^{-7}\, .
$$ 
it corresponds to the Teichm\"uller form $\chi_9$ \cite[Ex.~11.4]{CFG-Selecta}. 
For $I=I_{27}I'$ with $I'$ of degree $3k-27$ the condition becomes $c_j(I')=0$ 
for $j<3k/2-14$, and then $c_{3k/2}(I)=\alpha D\,c_{3k/2-14}(I')$.

\begin{proposition}\label{prop:quarticlifts}
For each of the $18$ octic invariants 
$$
g \in \{\alpha_4,\alpha_6,\alpha_{10},\alpha_{12},\alpha'_{12},\beta_{14},\alpha_{16},\beta_{16},\alpha_{18},\alpha_{20},\gamma_{20},\beta_{22},\beta'_{22},\alpha_{24},\gamma_{24},\beta_{26},\beta_{28},\alpha_{30}\}
$$ of weight $k$ there are an invariant $I_g$ of ternary quartics of degree $3k$, a $\Q$-linear combination of Dixmier--Ohno monomials \textup{(}$k\le12$\textup{)} or $I_{27}$ times such a combination \textup{(}$k\ge14$\textup{)}, and a polynomial $P_g$ in the forms of the list of weight $<k$, such that $c_j(I_g)=0$ for $j<3k/2$ and
\[
c_{3k/2}(I_g)=g-P_g .
\]
Consequently all $18$ forms lie in $T$, and so does the algebra $A$ they generate.
\end{proposition}

\begin{proof} 
The unknowns are the coefficients of $I_g$ (from $7$ Dixmier--Ohno monomials for $\alpha_4$ to $3166$ 
for $\alpha_{30}$) and of $P_g$ (all products of at least two forms of lower weight, at most $40$). 
We use $2900$ octics $f$ with integer coefficients in $[-3,3]$, taking $G$ to be the quartic with 
$f=G(u^2,uv,v^2)$ having only the monomials $x_1^ix_2^ex_3^l$ with $e\le1$. 
At each, the Dixmier--Ohno invariants of $Q^2+sG$ are computed exactly as polynomials in $s$ 
(by interpolation at $s=0,\dots,27$), and the octic invariants exactly from $J_2,\dots,J_{10}$. 
For every degree $j\le45$ an initial segment of these points separates the octic invariants of 
degree $j$: the $J$-monomials of degree $j$ have rank $\dim I_j$ modulo a prime there. 
The conditions are: $c_j(I'_g)=0$ at a separating set for degree $j$, for $j<3k/2-14c$ 
($c=0,1$ the exponent of $I_{27}$), and $\alpha^c D^c\,c_{3k/2-14c}(I'_g)=g-P_g$ at a separating 
set for degree $3k/2$. A solution is found modulo primes and lifted by the Chinese remainder theorem
and rational reconstruction. Every condition is then verified exactly: each value, multiplied by a 
common denominator, is an integer bounded by an explicit majorant $B$, and it is checked to 
vanish modulo primes whose product exceeds $2B$. By Lemma~\ref{lem:orderinduction}, 
applied inductively in $j$ to $I'_g$, we get $c_j(I'_g)=0$ for $j<3k/2-14c$ identically, and 
$\alpha^cD^cc_{3k/2-14c}(I'_g)-g+P_g$ is an octic invariant of degree $3k/2$ vanishing at a 
separating set, hence zero. By \cite[Thm.~11.6, Prop.~11.1]{CFG-Selecta}, we find $g-P_g\in T$; 
since $P_g\in T$ by induction on $k$, it follows that  $g\in T$.
\end{proof}

\subsection{The ring $T$}\label{ss:T}
Let $A\subset T$ be the subalgebra generated by the $18$ forms of Proposition~\ref{prop:quarticlifts}, and let $x$ run over the $15$ elements
\begin{equation}\label{eq:seeds}
1,\ r_{12},\ r_{16},\ r_{18},\ r_{20},\ r_{22},\ r_{12}^2,\ r_{24a},\ r_{24b},\ r_{24c},\ r_{24d},\ r_{12}r_{16},\ r_{12}r_{18},\ r_{30},\ r_{12}^3
\end{equation}
of $R$ (see Table~\ref{tab:generators}).

\begin{theorem}\label{thm:siegel}
\begin{enumerate}[label=(\alph*)]
\item We have $A=T$.
\item We have $\chi_{28}R\subset T$ \textup{(}also Theorem~\ref{thm:TCM}(b)\textup{)}, 
and $R$ is generated as a $T$-module by the elements \eqref{eq:seeds}.
\end{enumerate}
\end{theorem}

\begin{proof}
Write $\bar\theta=(\theta_1,\dots,\theta_5)$ for the first five parameters of Theorem~\ref{thm:hsop} and $S=\Q[\bar\theta]$; all $\theta_i$ lie in $A$. Let $N_T(t)$ be the polynomial of Theorem~\ref{thm:hilbert}, obtained from Runge's series.

\emph{Step 1: $\chi_{28}R\subset A$.} For each $x$ in \eqref{eq:seeds}, $\chi_{28}x$ is an explicit $\Q$-linear combination of monomials in the $18$ generators. These identities are proved exactly. The coefficients are found by the Chinese remainder theorem and rational reconstruction, 
and both sides are evaluated exactly at $2039$ octics with integer coefficients. 
These points separate $R_k$ for $k\le64$, because the basis $\theta^\alpha b$ of $R_k$ 
(Corollary~\ref{cor:free}) has rank $\dim R_k$ modulo a prime there; 
a rank modulo $p$ is a lower bound for the rank over $\Q$. 
Next, we have $A\cdot\{x\}+\theta R=R$ in all weights $\le108=\deg N(t)$, 
again by a rank computation modulo $p$. 
Hence $N=\{y\in R:\chi_{28}y\in A\}$, an $A$-module containing all $x$, 
satisfies $N+\theta R=R$; by the graded Nakayama lemma we get $N=R$.

\emph{Step 2: $\dim A_k\ge\dim T_k$.} The module $\bar R=R/\chi_{28}R$ is free over 
$S$ (Corollary~\ref{cor:free}), and $\bar R/\bar\theta\bar R=R/\theta R$. 
In each weight $k\le106=\deg N_T$ the image of $A_k$ in $R/\theta R$ 
has dimension at least (and in fact exactly) $[t^k]N_T$, by a rank computation modulo $p$. 
Choose homogeneous $a_i\in A$ whose images in $R/\theta R$ are linearly independent, 
as many as the coefficient of $t^k$ in $N_T$ of them in weight $k$. Their images in $\bar R$ 
generate a free $S$-submodule, since homogeneous elements of a graded free $S$-module 
that are independent modulo $\bar\theta$ are part of a basis. 
Its Hilbert series is $N_T(t)/\bigl((1-t^{12})^3(1-t^{20})(1-t^{30})\bigr)$. 
Together with $\chi_{28}R\subset A$ this gives, by Runge's result on the Hilbert series 
(\cite[Section 4]{Ru2}),
\[
\dim A_k\ge[t^k]\Bigl(t^{28}H_R(t)+\frac{N_T(t)}{(1-t^{12})^3(1-t^{20})(1-t^{30})}\Bigr)=[t^k]\,(1-t^{18})H_M(t)=\dim T_k .
\]
Since $A\subset T$ (Proposition~\ref{prop:quarticlifts}), 
Step~2 gives $A=T$.
This proves (a). By Step~1, $\chi_{28}R\subset A=T$, 
and $A\cdot\{x\}+\theta R=R$; since $\theta\subset A_+$, the graded Nakayama lemma
over $A$ gives $A\cdot\{x\}=R$, which is (b). 
\end{proof}

\begin{corollary}\label{cor:siegelgens}
The $18$ forms of Proposition~\ref{prop:quarticlifts} minimally generate $T$. Hence $R(\Gamma_3)$ 
is minimally generated by $\chi_{18}$ and Siegel modular forms $F_g$ of weights 
$$
4,6,10,12,12,14,16,16,18,20,20,22,22,24,24,26,28,30,
$$ 
where $F_g$ is obtained from the form $F_{I_g}$ attached to $I_g$ by subtracting the polynomial 
$P_g$ evaluated at lifts of lower weight. This recovers \cite[Thm.~3.1]{L-R} independently of \cite{Tsuyumine}.
\end{corollary}

\begin{proof}
By Theorem~\ref{thm:siegel} the $18$ forms generate $T$, and $\rho(F_g)=g$ 
up to a nonzero constant. In each weight $k$ for generators, the products of 
at least two forms of lower weight are linearly independent, and 
together with the generators of weight $k$ they have rank $\dim T_k$, 
at the sample points modulo a prime; so no generator lies in the 
subalgebra generated by the others. 

If $\chi_{18}$ were a polynomial $P$ in forms of weight $<18$, say 
$\chi_{18}=P(F_4,\ldots,F_{16}')$ then each monomial of $P$ 
is a product of at least two generators as these are all 
of weight $< 18$.  Applying restriction $\rho$ gives
$P(\alpha_4,\alpha_6,\alpha_{10}, \alpha_{12},\alpha'_{12}, \beta_{14}, \alpha_{16}, \beta_{16})$.
This is a linear relation 
among the monomials of weight $18$ in the generators. There are six of these
$\alpha_4\beta_{14}, \alpha_6\alpha_{12}, \alpha_6\alpha'_{12}, \alpha_4^2\alpha_{10}, \alpha_6^3, \alpha_4^3\alpha_6$.
One checks that these are independent as in the first part of the proof. 
Now apply Proposition~\ref{prop:siegelgens}(b).
\end{proof}

\end{section}
\begin{section}{A dimension formula}
For the ring $R(\Gamma_2)$ a dimension formula can be found by using the valuation on $R(\Gamma_2)$ given by the
divisor $\mathcal{A}_{1,1}$ of $\mathcal{A}_2$, see  \cite{vdG-SMF}. This leads to an exact sequence for even $k$
$$
0 \to M_k^{\geq 2n+2}(\Gamma_2) \to M_k^{\geq 2n}(\Gamma_2) \to {\rm Sym}^2(M_{k+2n}^{\geq n}(\Gamma_1))\to 0
$$
where the filtration on $R(\Gamma_2)$ refers to the order along $\mathcal{A}_{1,1}$, 
but the filtration on $R(\Gamma_1)$ refers to the order of vanishing at the cusp; 
for odd $k$ there is an additional argument.
A similar approach can be used to find the dimension formula for 
$R(\overline{\mathcal{H}}_3)$ using the order of vanishing along $\delta_1$.
It involves quite  lot of work, so we give the results but refrain from giving the proofs. 

\begin{definition}\label{def:levelone-lead}
For $J\in R^{\ge\nu}_k$ call $\lead_\nu(J)$ \emph{level one} if it lies in 
$\Ev(M_{\nu,k})\otimes M_{k+\nu}$, that is, its genus~$2$ factors are Weierstrass 
values of forms of level one. 
\end{definition}

\begin{theorem}\label{th:descent}
For every even $\nu \geq 0$  the leading terms of elements of $T\cap R^{\ge\nu}$ 
are exactly the leading terms in $\mathrm{lead}_\nu(R^{\ge\nu})$ 
that are of level one. Consequently $J\in R$ lies in $T$ if and only if, 
after successively subtracting elements of $T$ with the same leading term, 
every leading term that occurs in orders $<8$ is of level one.
\end{theorem}

The dimension of the space of leading terms $\lead_\nu(T\cap R^{\ge\nu})$  of level one
can be expressed in formulas of spaces of genus $1$ modular forms.  
Using this one arrives at the following
formula for the dimension of $T_k$.

We write  $m(k)=\dim M_k(\Gamma_1)$, and let $S_k(\Gamma_1)\subset M_k(\Gamma_1)$ be the space
of cusp forms. Moreover, we put  
$$
\Phi(w)=m(w-26)+m(w-28)+m(w-36)\, .
$$ 
For even $w$ we put
\begin{align*}
L_0(w)&=\tbinom{m(w)+1}2, \qquad
L_2(w)=\tbinom{m(w-10)+1}2+m(w-10)\dim S_{w-8}, \\
L_4(w)&=\tbinom{m(w-20)+1}2+m(w-20)\bigl(m(w-18)+\dim S_{w-16}\bigr), \\
L_6(w)&=m(w-30)\,\Phi(w), \\
\mathrm{Sym}^L_0(w)&=\tbinom{m(w)+2}3, \qquad
\mathrm{Sym}^L_2(w)=\tbinom{m(w-10)+2}3+\tbinom{m(w-10)+1}2\dim S_{w-8},\\
\mathrm{Sym}^L_4(w)&=\tbinom{m(w-20)+2}3+\tbinom{m(w-20)+1}2\bigl(m(w-18)+\dim S_{w-16}\bigr),\\
\mathrm{Sym}^L_6(w)&=\tbinom{m(w-30)+1}2\,\Phi(w),
\end{align*}
except that we put $L_2(10)=\mathrm{Sym}^L_2(10)=0$.
\begin{corollary}\label{def:fnu}
Define the function $f_{\nu}(k)$ by
\[
f_\nu(k)=\mathrm{Sym}^L_\nu(k)+m(k-5\nu)\sum_{n\ge1}L_\nu(k-10n)\qquad(\nu=0,2,4,6).
\]
Then for $k$ even we have
$$
\dim T_k=f_0(k)+f_2(k)+f_4(k)+f_6(k)+\dim R_{k-28}\, .
$$
\end{corollary}

Of course, the dimension may also be obtained from the dimension formula of Runge and Tsuyumine.

\end{section}

\end{document}